\documentclass[pdflatex,sn-mathphys-ay]{sn-jnl}

\usepackage{graphicx}
\usepackage{amsmath,amssymb,amsfonts}
\usepackage{amsthm}
\usepackage{mathtools}
\usepackage{enumitem}
\usepackage{tikz}
\usepackage{xcolor}
\usepackage{manyfoot}
\usepackage{booktabs}
\usepackage{placeins}
\usepackage{flafter}
\usepackage{microtype}
\usepackage{bookmark}

\hypersetup{
  pdftitle={A Symbol Calculus for Quadrature by Expansion: Stability of Two-Sided QBX on Smooth Boundaries},
  pdfauthor={Erli Wind-Andersen}
}

\theoremstyle{thmstyleone}
\newtheorem{theorem}{Theorem}[section]
\newtheorem{lemma}[theorem]{Lemma}

\newtheorem{corollary}[theorem]{Corollary}

\theoremstyle{thmstyletwo}
\newtheorem{remark}[theorem]{Remark}

\theoremstyle{thmstylethree}
\newtheorem{definition}[theorem]{Definition}

\numberwithin{equation}{section}
\begin{document}

\title[A Symbol Calculus for Quadrature by Expansion]{A Symbol Calculus for Quadrature by Expansion: Stability of Two-Sided QBX on Smooth Boundaries}

\author*[1]{\fnm{Erli} \sur{Wind-Andersen}}\email{erli.wind-andersen@mssm.edu}

\affil*[1]{\orgdiv{Department of Genetics and Genomic Sciences}, \orgname{Icahn School of Medicine at Mount Sinai}, \orgaddress{\city{New York}, \state{NY 10029}, \country{USA}}}

\abstract{Quadrature by expansion (QBX) accurately evaluates layer potentials, but its truncation also modifies the boundary integral operators in which it is used. We develop a symbol calculus by representing Laplace QBX as a moment-constrained functional acting along the boundary normal. Its flat frequency response is a Poisson distribution function, while the circle and sphere admit exact binomial and negative-binomial symbols. For the Laplace double layer, averaging the two QBX traces and restoring the jump exactly cancels the leading filtering defect. On compact, closed $C^4$ curves and surfaces in two and three dimensions, with exactly integrated expansion coefficients, we prove operator-norm convergence and identify its sharp first-order curvature constant $B$. For expansion order $p\ge2$, the defect norm is $rB+O(r^{5/3})$, where $B$ is the maximum of an explicit direction-dependent symbol. In contrast, the one-sided trace defect tends to $1/2$ in operator norm, while the two-sided principal-value approximations form a collectively compact family. On analytic planar curves, we additionally prove order-$(p+1)$ convergence of the exact-coefficient Nystr\"om discretization. An exact aliasing identity explains the error floor associated with fixed coefficient oversampling. Numerical results on planar curves and spheroids illustrate the spectral and conditioning consequences. The general Helmholtz operator theorem and fully discrete three-dimensional convergence remain open.}



\maketitle

\section{Introduction}
A boundary evaluation rule can be accurate on smooth densities while changing the stability of the integral equation in which it is used. Quadrature by expansion (QBX) evaluates a layer potential through an off-boundary local expansion~\citep{klockner2013}, and it is used in fast solvers in two and three dimensions~\citep{RachhKlocknerONeil2017,WalaKlockner2019}. Truncation also suppresses high tangential frequencies, even when pointwise evaluation error on smooth densities is small. For a double-layer equation, the crucial distinction is whether this filtering acts on the jump term itself or only on the principal-value contribution.

Existing QBX analyses quantify truncation and coefficient-quadrature error \citep{epstein2013,afklinteberg2017,wala2018,Barnett2014}. The original formulation also distinguishes one-sided and averaged evaluation, noting high-frequency attenuation \citep[Sections 3.2 and 3.5]{klockner2013}, while exact-jump formulations appear in \citet{dominguez_elastic}. More recently, Lin, Wei, and Kl\"ockner \citeyearpar[Eq.~(13)]{qbmax2026} obtained the flat-boundary relative truncation error
\[
\gamma(p+1,\mu)/p!=1-\varphi_p(\mu),
\]
identifying precisely the frequency response studied here. Our question is how this filtering affects the spectrum and stability of boundary integral operators, and under what conditions the resulting Nystr\"om discretization converges. Wala~\citeyearpar{wala2019} identified collective compactness of QBX operator approximations as an open problem. For the exact-coefficient two-sided Laplace family, Theorem~\ref{thm:smooth-boundary-defect} gives operator-norm convergence, which is stronger. Families built with coefficient quadrature, where Nystr\"om theory actually needs collective compactness, remain open. We approach these questions by treating each target evaluation as a moment-constrained row acting along the boundary normal and examining its frequency response.

The normal-row viewpoint provides an exact starting point: for Laplace potentials, the QBX expansion is equivalent to applying a one-dimensional Taylor rule along the boundary normal, independently of the ambient dimension. On a flat boundary, this rule acts as a frequency filter described by a Poisson distribution function; on the circle and sphere, the corresponding symbols admit explicit binomial and negative-binomial forms. These models expose how truncation modifies the operator and motivate the cancellation underlying the two-sided construction. For compact $C^4$ curves and surfaces in dimensions two and three, we prove that the exact-coefficient Laplace approximation satisfies
\[
\|K^Q_r-K\|_{L^2\to L^2}
=rB+O(r^{5/3}),\qquad p\ge2,
\]
where $B$ is the maximum of an explicit directional curvature symbol. On analytic planar curves, we additionally establish stability and order-$(p+1)$ convergence of the exact-coefficient Nystr\"om discretization under the stated regularity assumptions.

The distinction between one-sided and two-sided QBX arises from a cancellation. On a flat boundary, the two one-sided evaluations have the same frequency response, so retaining the jump exactly removes the leading filtering error of the double-layer operator. Curvature breaks this symmetry at the next order. We derive an explicit first-order defect coefficient $b_1$, which depends on curvature along the direction of oscillation and, on surfaces, curvature perpendicular to it. Two independent calculations, using the normal propagator and the layer-potential kernel, give the same coefficient. The kernel formulation also exposes the exact cancellation of the flat contribution, while uniform Taylor-remainder estimates, localization, and oscillatory test functions establish the corresponding sharp operator-norm asymptotic.

More precisely, let $\varphi_p(\mu)$ denote the flat QBX filter, with $\mu=r|\xi|$ the tangential frequency scaled by the expansion radius. The leading curvature-dependent defect is described by
\[
b_1(x,\hat\xi,\mu)
=\frac14\left[
\kappa_\xi\mu\varphi_p''(\mu)
+\kappa_\perp\left(
\varphi_p'(\mu)+\frac{1-\varphi_p(\mu)}{\mu}
\right)\right].
\]
Here $\kappa_\xi$ is the normal curvature in the direction of oscillation and $\kappa_\perp$ is the sum of curvatures in the transverse tangential directions. For planar curves, $\kappa_\perp=0$, leaving a single curvature term; on surfaces, the second contribution is essential. The formula therefore reveals a directional effect that cannot be captured by simply extending the planar analysis to three dimensions. Its maximum over boundary points, tangential directions, and scaled frequencies is precisely the sharp first-order operator-norm coefficient $B$ established in Section~\ref{sec:operator-convergence}.

The distinction carries over to discretization, where coefficient quadrature introduces an additional source of error. In two dimensions, an exact aliasing identity explains why fixed coefficient oversampling can produce an error floor even as the boundary grid is refined. Numerical spectra and iterative solves on planar curves and axisymmetric surfaces reveal the practical consequences of filtering: one-sided QBX can drive high-frequency eigenvalues toward zero, while restoring the jump exactly preserves the stability of the underlying second-kind formulation in the tested regimes. The sphere and spheroid calculations further support the predicted curvature dependence, although these finite-dimensional results do not establish a general three-dimensional discrete convergence theorem.

The article is organized as follows. Section~\ref{sec:rows} introduces the normal-row formulation and its moment conditions, and Section~\ref{sec:exact} develops the exact flat, circular, and spherical symbols. Section~\ref{sec:symbol} derives the directional curvature defect through normal propagation and an independent kernel calculation. Section~\ref{sec:operator-convergence} establishes the smooth-boundary operator-norm theorem, the one-sided obstruction, collective compactness, and inverse stability. Section~\ref{sec:discrete} treats Nystr\"om convergence, coefficient-quadrature aliasing, and pre-asymptotic behavior. Section~\ref{sec:numerics} compares the analytical predictions with numerical results in two and three dimensions, while Section~\ref{sec:discussion} discusses their implications and the remaining open problems. Appendix~\ref{app:analytic} contains the proof of Theorem~\ref{thm:analytic-proposed}.

\section{Normal rows and moment reproduction}\label{sec:rows}
\begin{figure}[tbp]
\centering
\includegraphics[width=.9\textwidth]{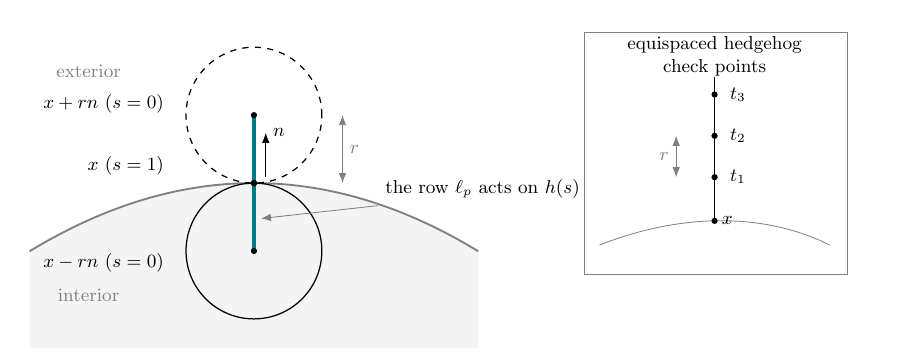}
\caption{QBX geometry and the normal row. The target $x$ has interior and exterior expansion centers $x-rn$ and $x+rn$, respectively, where $n$ is the outward normal. Along either center-to-target segment, $s=0$ at the center and $s=1$ at the target. The inset illustrates equispaced hedgehog check points.}
\label{fig:normal-row-geometry}
\end{figure}

Fix a smooth boundary $\Gamma\subset\mathbb{R}^d$, a target $x\in\Gamma$, and an expansion center $c=x\mp rn(x)$ on either side of the boundary. Although QBX is constructed from a local expansion in $d$ variables, its evaluation at $x$ has a simpler representation. For a harmonic field $u$ near the center-to-target segment, define $h(s)=u(c+s(x-c))$. The order-$p$ QBX evaluation is then exactly
\[
\ell_p[h]=\sum_{j=0}^{p}\frac{h^{(j)}(0)}{j!}.
\]
Thus, the multidimensional expansion reduces at the target to a one-dimensional Taylor functional along the boundary normal. This identity holds in every dimension and provides the starting point for our symbol calculus. Fig.~\ref{fig:normal-row-geometry} shows the normal-row geometry.

To see this, write the degree-$p$ Taylor polynomial of $u$ at $c$ as
\[
T_pu(x)=\sum_{j=0}^{p}\frac{1}{j!}
\bigl((x-c)\cdot\nabla\bigr)^j u(c).
\]
Since $h^{(j)}(0)=((x-c)\cdot\nabla)^j u(c)$, evaluation along the normal segment gives precisely $\ell_p[h]$. For harmonic $u$, each homogeneous Taylor term is itself harmonic, so this polynomial coincides with the truncated solid-harmonic expansion used by QBX. Moreover, $\ell_p$ reproduces evaluation at $s=1$ for every polynomial of degree at most $p$. Equivalently,
\[
\ell_p[(s-1)^j]=\delta_{j0},
\qquad 0\le j\le p.
\]
These moment conditions characterize the polynomial reproduction underlying QBX and provide a common language for other target-side evaluation rules.

\begin{figure}[tbp]
\centering
\includegraphics[width=.9\textwidth]{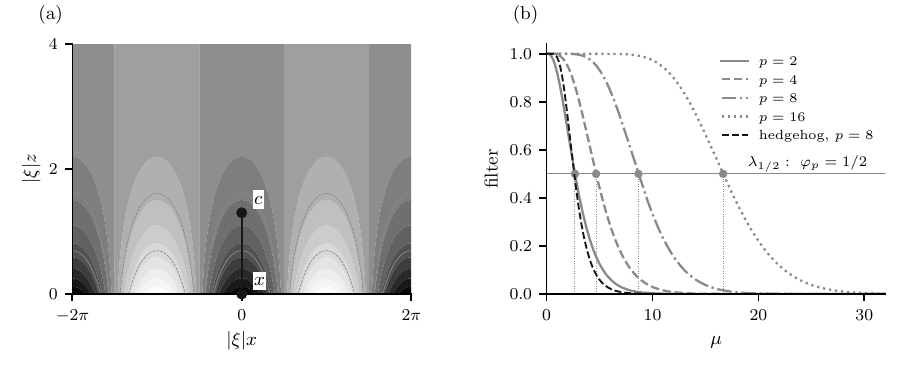}
\caption{The flat frequency response. (a) An evanescent harmonic wave with a boundary target and exterior expansion center. (b) Exact QBX filters $\varphi_p(\mu)=\mathbb P(\operatorname{Poisson}(\mu)\le p)$ for $p=2,4,8,16$, compared with the order-eight equispaced hedgehog filter (dashed). Increasing $p$ moves the filter transition to higher frequencies. Markers show the half-heights, near $\mu=p+\tfrac23$ for QBX.}
\label{fig:flat-frequency-filter}
\end{figure}

To understand what these conditions imply for an operator, consider a flat boundary and a tangential Fourier mode with frequency $\xi$. Its harmonic extension into either half-space decays exponentially with distance from the boundary. Normalizing the field at the target, its profile along the center-to-target segment is $h_\xi(s)=e^{\mu(s-1)}$, where $\mu=r|\xi|$. Applying the QBX row gives
\[
\varphi_p(\mu)
=\ell_p[h_\xi]
=e^{-\mu}\sum_{j=0}^{p}\frac{\mu^j}{j!}
=\mathbb P\{\operatorname{Poisson}(\mu)\le p\}.
\]
The moment conditions ensure that $\varphi_p(\mu)=1+O(\mu^{p+1})$ as $\mu\to0$, while $\varphi_p(\mu)\to0$ as $\mu\to\infty$. Thus, QBX preserves low tangential frequencies to order $p+1$ but attenuates sufficiently high frequencies. This filtering is intrinsic to the evaluation rule, before any boundary integral equation is discretized. The filter crosses $\tfrac12$ near $\mu=p+\tfrac23$, the median of a Gamma$(p+1)$ variable. So order-$p$ QBX passes tangential frequencies up to roughly $(p+\tfrac23)/r$ and suppresses those above. The same calculation applies to any evaluation rule that satisfies the moment conditions. For example, the equispaced hedgehog~\citep{MorseRahimianZorin2021} extrapolates the field from $P+1$ check points at distances $r,2r,\dots,(P+1)r$ along the normal (Fig.~\ref{fig:normal-row-geometry}, inset). Its flat filter is $1-(1-e^{-\mu})^{P+1}$, and its half-height lies near $\log\big((P+1)/\log2\big)$. At comparable order it therefore resolves a much narrower band than QBX: for $P=8$ the half-height is about $2.6$, against $8.7$ for QBX (Fig.~\ref{fig:flat-frequency-filter}(b)). Fig.~\ref{fig:flat-frequency-filter} shows the evanescent field and the flat frequency filters.

To see how this filtering enters a boundary integral equation, consider the Laplace double-layer potential
\[
(\mathcal D\sigma)(z)
=\int_\Gamma\frac{\partial G_d(z,y)}{\partial n_y}\sigma(y)\,dS_y,
\qquad z\notin\Gamma,
\]
where $G_d$ is the Laplace fundamental solution in dimension $d$, and $n_y$ is the outward normal at the source point. Denote its exterior and interior boundary traces by $D^+$ and $D^-$, respectively. The jump relations give
\[
D^\pm=K\pm\frac12 I,\qquad K=\frac12(D^++D^-),
\]
where $K$ is the principal-value double-layer operator. One-sided QBX approximates either trace, including its jump, by evaluating an expansion from the corresponding side. The two-sided construction instead uses the average of these approximations for $K$ and inserts the jump exactly. For the interior problem, the resulting operator is
\[
A^Q_r=-\tfrac12I+K^Q_r,\qquad K^Q_r=\tfrac12\big(D^{Q,+}_r+D^{Q,-}_r\big),
\]
This distinction determines whether the frequency filtering acts on the jump itself or only on the approximated principal-value contribution.

The flat model also reveals why the treatment of the jump matters. For the Laplace double layer on a flat boundary, the principal-value operator vanishes, while the exterior and interior traces have Fourier multipliers $+1/2$ and $-1/2$, respectively. Applying the QBX row multiplies both by the same filter,
\[
\widehat{D^{Q,\pm}_r}(\xi)
=\pm\frac12\varphi_p(r|\xi|).
\]
The one-sided interior operator therefore loses its high-frequency multiplier, whereas the average of the two approximations vanishes identically. In the two-sided exact-jump construction, this average approximates the principal-value operator, while the jump $-I/2$ is retained exactly. On a flat boundary, the resulting operator coincides with the continuous interior double-layer operator for every expansion order and center distance.

\FloatBarrier
\section{Exact models: circle and sphere}\label{sec:exact}
The flat calculation identifies the cancellation underlying two-sided QBX, but does not tell us what remains when the boundary is curved. The circle and sphere provide exact answers. Rotational symmetry diagonalizes both the continuous layer operators and their QBX approximations in Fourier modes or spherical harmonics, allowing the one-sided filters to be computed mode by mode. These formulas distinguish the attenuation common to both sides from the curvature-dependent difference that survives when the jump is restored exactly.

On the unit circle, consider a Fourier mode $e^{im\theta}$ with $m\ge1$ (negative modes follow by symmetry). Its harmonic extensions have radial factors $\rho^m$ in the interior and $\rho^{-m}$ in the exterior. For a boundary target at $\rho=1$, the corresponding expansion centers lie at $1-r$ and $1+r$. Taylor expansion about these centers, evaluated at the target and truncated at order $p$, gives
\begin{align*}
F_p^-(m)&=\sum_{j=0}^{\min(p,m)}\binom{m}{j}r^j(1-r)^{m-j},\\
F_p^+(m)&=\sum_{j=0}^{p}\binom{m+j-1}{j}\frac{r^j}{(1+r)^{m+j}}.
\end{align*}
These are familiar probability sums: the first is the cumulative distribution function of a binomial random variable with parameters $(m,r)$, and the second is that of a negative-binomial random variable with parameters $(m,r/(1+r))$, using the convention specified by the displayed sum. The exterior formula also admits a useful interpretation. Since
\[
t^{-m}=\mathbb E[e^{-(t-1)Y_m}]
\]
for $Y_m\sim\operatorname{Gamma}(m,1)$, linearity of the normal row gives
\[
F_p^+(m)=\mathbb E[\varphi_p(rY_m)].
\]
Thus, the exterior QBX filter is a Gamma mixture of the flat Poisson filter, whereas the interior filter follows directly from a truncated polynomial. Both formulas are exact for every nonzero Fourier mode.

On the unit sphere, the same calculation applies to spherical harmonics of degree $\ell$. The interior harmonic extension has radial dependence $\rho^\ell$, but the exterior extension decays as $\rho^{-(\ell+1)}$, rather than $\rho^{-\ell}$. This shift produces the exact filters
\begin{align*}
F_p^+(\ell)
&=\mathbb P\left\{\operatorname{NB}\left(\ell+1,\frac{r}{1+r}\right)\le p\right\},\\
F_p^-(\ell)
&=\mathbb P\{\operatorname{Bin}(\ell,r)\le p\}.
\end{align*}
The exterior filter is therefore a Gamma mixture with shape parameter $\ell+1$, while the interior retains the binomial form. Unlike the circle, the sphere also has a nonzero principal-value double-layer multiplier on every harmonic degree. Both differences contribute to the defect of the two-sided scheme. Their combined effect will reveal why surface curvature cannot be described by the planar correction alone.

The difference becomes explicit when we form the two-sided approximation of the principal-value double-layer operator $K=(D^++D^-)/2$. On the unit sphere, the degree-$\ell$ multipliers are $D_\ell^+=\ell/(2\ell+1)$, $D_\ell^-=-(\ell+1)/(2\ell+1)$, and $K_\ell=-1/[2(2\ell+1)]$. The defect $E_\ell=(K^Q_r-K)_\ell$, where $K^Q_r=(D^{Q,+}_r+D^{Q,-}_r)/2$, is therefore exactly
\[
E_\ell
=\frac14(F_p^+-F_p^-)
+\frac{K_\ell}{2}(F_p^++F_p^--2).
\]
The first term measures the difference between the two filters; the second records their action on the nonzero principal-value operator. Taking $r\to0$ with $\mu=\ell r>0$ fixed gives
\[
\frac{E_\ell}{r}
\longrightarrow
\frac14\left[
\mu\varphi_p''(\mu)
+\varphi_p'(\mu)
+\frac{1-\varphi_p(\mu)}{\mu}
\right].
\]
The origin of the first-order correction can be seen by setting $\mu=\ell r$ and expanding the exact filters as $r\to0$, with $\mu>0$ fixed. Writing $\varphi_p=\varphi_p(\mu)$, we obtain
\begin{align*}
F_p^+(\ell)&=\varphi_p+r\varphi_p'+\frac{\mu r}{2}\varphi_p''+O(r^2),\\
F_p^-(\ell)&=\varphi_p-\frac{\mu r}{2}\varphi_p''+O(r^2),\\
K_\ell&=-\frac{r}{4\mu}+O(r^2).
\end{align*}
The term $r\varphi_p'$ arises from the additional exterior radial power, while the terms involving $\mu\varphi_p''$ reflect the different curvature corrections to the two filters. The principal-value multiplier contributes the remaining term proportional to $(1-\varphi_p)/\mu$. Substitution into the exact defect identity gives the stated first-order coefficient.
On the circle, only the first contribution, $\mu\varphi_p''(\mu)/4$, remains. The sphere therefore exhibits precisely the additional term associated with transverse curvature in the general coefficient $b_1$. This is an exact computation on the sphere; Section~\ref{sec:operator-convergence} shows that the same coefficient governs the operator norm on general smooth boundaries.

The stability consequence is particularly transparent on the circle. For the interior Laplace Dirichlet equation, the continuous double-layer operator has multiplier $-1/2$ on every nonzero Fourier mode. One-sided QBX and the two-sided exact-jump construction instead have the multipliers
\[
D^{Q,-}_r:\ -\tfrac12F^-_p(|m|),\qquad A^Q_r:\ -\tfrac12+\tfrac14\big(F^+_p(|m|)-F^-_p(|m|)\big).
\]
At fixed expansion radius, both filters vanish as $|m|\to\infty$, so the one-sided eigenvalues approach zero, while the exact-jump eigenvalues approach $-1/2$. Indeed, since $0\le F_p^\pm\le1$, the latter remain in $[-3/4,-1/4]$ for every order and radius. More importantly, their deviation from $-1/2$ is uniformly $O(r)$ as $r\to0$. Thus, the exact-jump construction not only prevents spectral collapse but recovers the continuous operator's stability in the small-radius limit. The constant mode, reproduced exactly by both constructions, has eigenvalue $-1$.

\section{Smooth-boundary symbol calculus}
\label{sec:symbol}
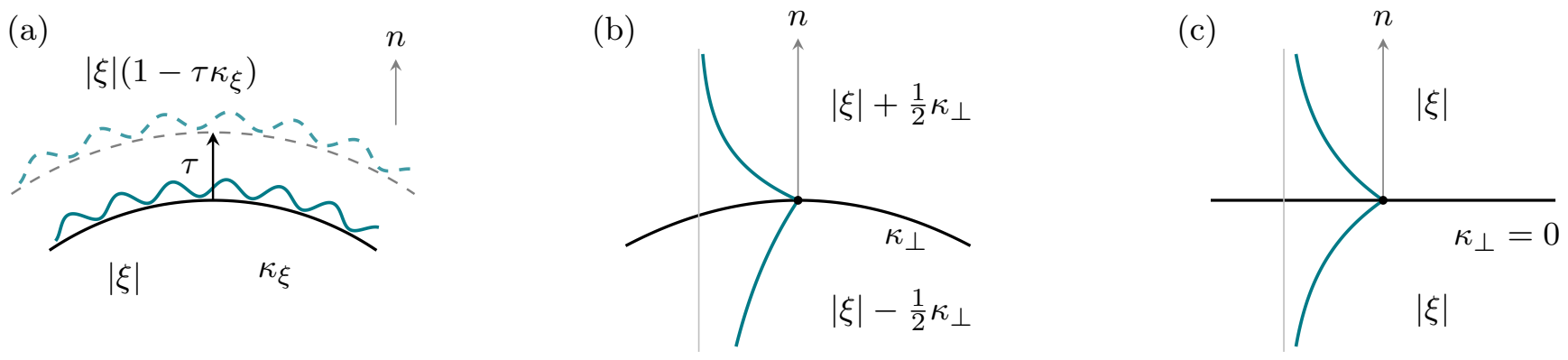
\begin{figure}[tbp]
\centering
\resizebox{0.95\textwidth}{!}{%
\begin{tikzpicture}[x=1cm,y=1cm,>=stealth,font=\small,
  boundary/.style={black,line width=.8pt},
  reference/.style={gray,dashed,line width=.6pt},
  wave/.style={draw={rgb,255:red,0;green,122;blue,135},line width=.9pt}]
\path[use as bounding box] (-2.15,-1.8) rectangle (13.95,1.95);
\begin{scope}
\node[anchor=north west] at (-2.1,1.9) {(a)};
\draw[boundary] plot[domain=-34:34,samples=60] ({2.8*sin(\x)},{2.8*cos(\x)-2.8});
\draw[reference] plot[domain=-34:34,samples=60] ({3.45*sin(\x)},{3.45*cos(\x)-2.8});
\draw[wave] plot[domain=-32:32,samples=240]
  ({(2.92+.08*sin(36*\x))*sin(\x)},{(2.92+.08*sin(36*\x))*cos(\x)-2.8});
\draw[wave,dashed,opacity=.75] plot[domain=-32:32,samples=240]
  ({(3.57+.08*sin(36*\x))*sin(\x)},{(3.57+.08*sin(36*\x))*cos(\x)-2.8});
\draw[->,black,line width=.6pt] (0,0)--(0,.65) node[midway,left] {$\tau$};
\draw[->,gray] (1.75,.72)--(1.75,1.35) node[above,text=black] {$n$};
\node at (-.85,-.75) {$|\xi|$};
\node at (.6,-.72) {$\kappa_\xi$};
\node at (-.4,1.2) {$|\xi|(1-\tau\kappa_\xi)$};
\end{scope}
\begin{scope}[shift={(5.6,0)}]
\node[anchor=north west] at (-2.1,1.9) {(b)};
\draw[boundary] plot[domain=-1.65:1.65,samples=60] (\x,{-.16*\x*\x});
\draw[gray!50,line width=.4pt] (-.95,-1.45)--(-.95,1.45);
\draw[->,gray] (0,0)--(0,1.55) node[above,text=black] {$n$};
\draw[wave] plot[domain=0:1.4,samples=80] ({.95*(exp(-2.3*\x)-1)},\x);
\draw[wave] plot[domain=0:1.4,samples=80] ({.95*(exp(-.7*\x)-1)},{-\x});
\fill (0,0) circle (1.2pt);
\node[anchor=west] at (.18,.92) {$|\xi|+\tfrac12\kappa_\perp$};
\node[anchor=west] at (.18,-1.05) {$|\xi|-\tfrac12\kappa_\perp$};
\node[anchor=west] at (.7,-.38) {$\kappa_\perp$};
\end{scope}
\begin{scope}[shift={(11.2,0)}]
\node[anchor=north west] at (-2.1,1.9) {(c)};
\draw[boundary] (-1.65,0)--(1.65,0);
\draw[gray!50,line width=.4pt] (-.95,-1.45)--(-.95,1.45);
\draw[->,gray] (0,0)--(0,1.55) node[above,text=black] {$n$};
\draw[wave] plot[domain=0:1.4,samples=80] ({.95*(exp(-1.5*\x)-1)},\x);
\draw[wave] plot[domain=0:1.4,samples=80] ({.95*(exp(-1.5*\x)-1)},{-\x});
\fill (0,0) circle (1.2pt);
\node[anchor=west] at (.18,.92) {$|\xi|$};
\node[anchor=west] at (.18,-1.05) {$|\xi|$};
\node[anchor=west] at (.55,-.35) {$\kappa_\perp=0$};
\end{scope}
\end{tikzpicture}
}
\caption{The two curvature effects behind $b_1$. (a) On the parallel surface at normal distance $\tau$, a tangential oscillation has frequency $|\xi|(1-\tau\kappa_\xi)$, where $\kappa_\xi$ is the curvature along the oscillation. (b) Harmonic extensions decay at rate $|\xi|+\tfrac12\kappa_\perp$ outside and $|\xi|-\tfrac12\kappa_\perp$ inside, where $\kappa_\perp$ is the curvature transverse to the oscillation. (c) A planar curve has no transverse direction, so only effect (a) is present. The first effect gives the $\kappa_\xi$ term of $b_1$, and the second gives the $\kappa_\perp$ terms.}
\label{fig:curvature}
\end{figure}

The circle and sphere show how curvature modifies the two one-sided QBX filters, but their rotational symmetry hides the dependence on position and direction. Consider instead a smooth boundary $\Gamma\subset\mathbb{R}^d$, $d=2,3$, and a tangential oscillation of frequency $\xi$. The frequencies most affected by QBX satisfy $\mu=r|\xi|=O(1)$, so their wavelength is comparable to the expansion radius. At this scale the boundary looks flat as $r\to0$, but the first correction remembers its curvature. Two geometric effects enter (Fig.~\ref{fig:curvature}): the tangential frequency changes as one moves along the normal, and the normal decay rate of harmonic fields acquires a curvature correction.

This section derives the resulting first-order defect $b_1$ twice. The first derivation follows harmonic fields along the normal. It shows where each curvature term comes from, but it does not by itself give uniform estimates. The second works directly with the scaled layer kernel, and produces the same $b_1$ in the form that the proofs of Section~\ref{sec:operator-convergence} use. A reader interested in the mechanism can stop after the first derivation; a reader interested in the proofs can go straight to the second.

Fix $x\in\Gamma$, and let $n$ denote the outward
unit normal. We use the second fundamental form
$\mathrm{II}(v,w)=\langle D_vn,w\rangle$, with
positive curvature on convex surfaces. For a nonzero
tangential covector $\xi\in T_x^*\Gamma$, let
$\hat\xi=\xi^\sharp/|\xi|_g$ be its unit metric-dual
direction, and define
\[
\kappa_\xi=\mathrm{II}(\hat\xi,\hat\xi),
\qquad
\kappa_\perp=\operatorname{tr}_g\mathrm{II}-\kappa_\xi.
\]
Thus, $\kappa_\xi$ measures curvature along the
direction of oscillation, while $\kappa_\perp$
measures curvature transverse to it. The latter
vanishes for planar curves but is generally nonzero
on surfaces. To see how curvature affects the
frequency response, consider the parallel boundary
at signed normal distance $\tau$. Its induced metric
satisfies
\[
g_\tau=g+2\tau\mathrm{II}+O(\tau^2),
\]
so the magnitude of a fixed tangential covector
changes according to
\[
|\xi|_{g_\tau}
=|\xi|_g\left(1-\tau\kappa_\xi+O(\tau^2)\right).
\]
Consequently, the tangential frequency experienced
by a harmonic field changes as we move along the
normal. This is the geometric origin of the
directional curvature contribution; the transverse
contribution will emerge from the normal decay rate.

In a tubular neighborhood of $\Gamma$, write
points as $z=x+\tau n(x)$, where $\tau$ is the
signed outward-normal distance. In these coordinates,
the Laplacian takes the form
\[
\Delta=\partial_\tau^2+
(\operatorname{tr}_{g_\tau}\mathrm{II}_\tau)\partial_\tau+
\Delta_{g_\tau}.
\]
The middle term accounts for the change in surface
measure along the normal, while the tangential
Laplacian contains the metric variation described
above. For a high-frequency boundary oscillation,
the exterior and interior harmonic extensions have
normal logarithmic derivative symbols~\citep{taylor2011}
\begin{align*}
b_{\mathrm{ext}}(x,\xi)
&=-|\xi|_g-\frac{\kappa_\perp}{2}
+O(|\xi|_g^{-1}),\\
b_{\mathrm{int}}(x,\xi)
&=+|\xi|_g-\frac{\kappa_\perp}{2}
+O(|\xi|_g^{-1}).
\end{align*}
Both derivatives are taken in the outward-normal
direction; the interior field decays as $\tau$
becomes negative. The common correction
$-\kappa_\perp/2$ is the subprincipal contribution
to the normal propagation rate~\citep{gklp2022}. It vanishes for
planar curves but survives on surfaces. Together
with the variation of $|\xi|_{g_\tau}$, it
identifies the two curvature mechanisms entering
the first-order QBX defect. These local symbols
explain the geometric mechanism; the uniform operator
estimates will be established separately through
the layer kernel.

We now apply the normal-row functional to these
local propagation laws. Let $s\in[0,1]$ be the
center-to-target parameter of Section~\ref{sec:rows}, and set
$u=1-s$, so that $u=0$ at the boundary target
and $u=1$ at the expansion center. Integrating
the normal rates along the segment gives, to first
order in $r$, the normalized profiles
\[
h_\pm(s)\sim e^{\mu(s-1)}
\left[
1\mp\frac{r\kappa_\perp}{2}(1-s)
\pm\frac{r\kappa_\xi\mu}{2}(1-s)^2
\right],
\]
where the upper sign denotes the exterior field
and $\mu=r|\xi|_g$. The action of the normal row
on these profiles is particularly simple, since
differentiation of the flat filter inserts powers
of $s-1$:
\[
\ell_p\left[(s-1)^j e^{\mu(s-1)}\right]
=\varphi_p^{(j)}(\mu).
\]

Applying the row identity to the two profiles gives
the local first-order filter expansions
\[
F_p^\pm(x,\xi;r)
=\varphi_p(\mu)\pm\frac r2
\left[
\kappa_\perp\varphi_p'(\mu)
+\kappa_\xi\mu\varphi_p''(\mu)
\right]+O(r^2).
\]
The flat response is identical on both sides and
cancels in their difference, leaving a first-order
correction determined by the directional and
transverse curvatures. These expansions identify
the local symbol mechanism; they do not by themselves
supply uniform operator estimates. We obtain those
estimates for the two-sided defect below, using
cancellation in the scaled layer kernel.

The two-sided defect combines the difference between
the one-sided filters with their action on the
principal-value operator. For the Laplace double
layer, the leading high-frequency symbol of $K$ is
\[
\sigma(K)(x,\xi)
=-\frac{\kappa_\perp}{4|\xi|_g}
+O(|\xi|_g^{-2}).
\]
As in the sphere calculation, the first-order symbol
of the exact-jump defect $K^Q-K$ follows from
\[
\frac14(F_p^+-F_p^-)
+\frac{\sigma(K)}2(F_p^++F_p^--2).
\]
Substituting the one-sided expansions and using
$|\xi|_g=\mu/r$, we obtain
\[
b_1(x,\hat\xi,\mu)=\frac14\left[
\kappa_\xi\mu\varphi_p''(\mu)
+\kappa_\perp\left(
\varphi_p'(\mu)+\frac{1-\varphi_p(\mu)}{\mu}
\right)\right].
\]
The first term arises from the variation of
tangential frequency along the normal, while the
transverse-curvature terms come from the normal
decay rate and the principal-value operator.
For planar curves, $\kappa_\perp=0$, recovering
the circle coefficient; on the unit sphere,
$\kappa_\xi=\kappa_\perp=1$, recovering the exact
spherical asymptotic. In comparing the sphere
formulas, note that Section~\ref{sec:exact} uses $\mu=\ell r$,
whereas the local symbol uses
$\mu=r\sqrt{\ell(\ell+1)}
=(\ell+\tfrac12)r+O(r^2)$; this shift accounts
for the apparent difference in the coefficients
of $\varphi_p'$. The kernel calculation below
independently identifies $b_1$ as the leading
defect symbol and supplies the operator estimates
needed to establish its sharp norm contribution.

The same coefficient can be recovered directly from
the layer kernel, and this representation also
provides the basis for uniform operator estimates.
Fix $x\in\Gamma$ and write nearby source points as
$y=x+w+f_x(w)n(x)$, where $w\in T_x\Gamma$ and
\[
f_x(w)=-\frac12\mathrm{II}_x(w,w)+O(|w|^3).
\]
For the Laplace double layer, write its kernel as
$D(z,y)=c_d\,n_y\cdot(z-y)/|z-y|^d$, with
$c_2=1/(2\pi)$ and $c_3=1/(4\pi)$.
At $z=x+rt\,n(x)$, introduce the scaled variables
\[
w=r\omega,\qquad
\widetilde f_x(\omega;r)=r^{-2}f_x(r\omega),\qquad
a_x(\omega;r)=\omega\cdot\nabla_\omega\widetilde f_x
-\widetilde f_x.
\]
The surface Jacobian and source normal combine to
give the exact scaled-kernel identity
\[
D(x+rt\,n(x),y)\,dS_y
=\Phi_x(t,\omega;r)\,d\omega,
\]
\[
\Phi_x(t,\omega;r)
=c_d\frac{t+r\,a_x(\omega;r)}
{\bigl(|\omega|^2+
[t-r\widetilde f_x(\omega;r)]^2\bigr)^{d/2}}.
\]
Unlike the quadratic graph approximation, this
identity holds on the local surface graph, away
from coincident source and target points.
Its flat limit is
\[
\Phi_x(t,\omega;0)
=c_d\frac{t}{(|\omega|^2+t^2)^{d/2}},
\]
which is odd in the signed normal coordinate $t$.

The scaled kernel exposes the cancellation underlying the
two-sided construction. Let $\ell_p^+$ and $\ell_p^-$ denote
Taylor evaluation at $t=0$ from the centers $t=+1$ and $t=-1$,
and write $\delta_0[g]=g(0)$.

For exactly integrated QBX coefficients, each one-sided
approximation has the kernel representation
\[
(D^{Q,\pm}_r\sigma)(x)
=\int_\Gamma
\ell_p^\pm[D(x+rt\,n(x),y)]\sigma(y)\,dS_y,
\]
where the row acts on the signed normal variable $t$.
Since the expansion center is off the boundary, its
finitely many Taylor coefficients can be obtained by
differentiating under the integral. This identity does
not require convergence of the full local expansion at
the boundary target.

Comparing the average of these two evaluations with
the principal-value operator $K$, the local defect kernel is
\[
e_x(\omega;r)
=\frac12(\ell_p^++\ell_p^--2\delta_0)
[\Phi_x(\cdot,\omega;r)].
\]
At $r=0$, the flat kernel is odd in $t$, while
the two Taylor rows are reflections of one another.
Their contributions therefore cancel exactly:
\[
e_x(\omega;0)=0,\qquad \omega\ne0.
\]
The first surviving term comes from differentiating
the scaled kernel. Writing
$Q_x(\omega)=\mathrm{II}_x(\omega,\omega)$
and $H_\omega(t)=c_d(|\omega|^2+t^2)^{-d/2}$,
we obtain
\[
k_{1,x}(t,\omega)
=-\frac{Q_x(\omega)}2H_\omega(t)
+\frac{Q_x(\omega)}2tH_\omega'(t).
\]
This curvature term is even in $t$, so both
one-sided rows contribute equally. Thus the
first-order defect kernel is
\[
e_{1,x}(\omega)=
(\ell_p^+-\delta_0)[k_{1,x}(\cdot,\omega)].
\]
The flat contribution has disappeared, leaving
a kernel determined entirely by the local curvature.
Its Fourier transform will recover $b_1$.

We now identify the frequency response of the first
curvature kernel. Use the tangential Fourier transform
$\widehat f(\zeta)=\int e^{-i\omega\cdot\zeta}
f(\omega)\,d\omega$, and write $\mu=|\zeta|$.
In three dimensions, the standard transforms
\[
\mathcal F_\omega[(|\omega|^2+t^2)^{-3/2}]
=\frac{2\pi}{t}e^{-t\mu},
\]
\[
\mathcal F_\omega[(|\omega|^2+t^2)^{-5/2}]
=\frac{2\pi}{3t^3}(1+t\mu)e^{-t\mu},
\qquad t>0,
\]
allow us to transform $k_{1,x}$ explicitly.
Multiplication by
$Q_x(\omega)=\mathrm{II}_x(\omega,\omega)$
corresponds to contraction with
$-\nabla_\zeta^2$. For a radial function
$F(\mu)$, the relevant identity is
\[
\mathrm{II}_x:\nabla_\zeta^2F
=\kappa_\zeta F''(\mu)
+\kappa_\perp\frac{F'(\mu)}{\mu}.
\]
Applying these formulas gives
\[
\widehat{k}_{1,x}(t,\zeta)
=\frac{e^{-t\mu}}4
\left[
t^2\mu\kappa_\zeta
-\kappa_\perp\left(t+\frac1\mu\right)
\right],
\qquad d=3.
\]
For a planar curve, the corresponding
one-dimensional transform is
\[
\widehat{k}_{1,x}(t,\zeta)
=\frac{\kappa_\zeta}{4}t^2\mu e^{-t\mu},
\qquad d=2.
\]
These expressions are understood for $\zeta\ne0$,
with the intermediate nonintegrable kernels interpreted
distributionally. The transverse-curvature term
appears only in three dimensions, and its boundary
limit recovers the principal-value symbol
$-\kappa_\perp/(4\mu)$ obtained from normal
propagation.

We now apply the normal-row functional to the transformed curvature kernel. Since $k_{1,x}$ is even in $t$, its two one-sided evaluations agree. Using $\ell^+_p[t^je^{-\mu t}]=(-1)^j\varphi^{(j)}_p(\mu)$, the row evaluation gives
\[
\ell^+_p[\hat k_{1,x}]=\frac14\Big[\kappa_\zeta\mu\varphi''_p+\kappa_\perp\Big(\varphi'_p-\frac{\varphi_p}{\mu}\Big)\Big],
\]
and subtracting the boundary value $\hat k_{1,x}(0,\zeta)=-\kappa_\perp/(4\mu)$ gives
\[
\boxed{\hat e_{1,x}(\zeta)=\frac14\Big[\kappa_\zeta\mu\varphi''_p(\mu)+\kappa_\perp\Big(\varphi'_p(\mu)+\frac{1-\varphi_p(\mu)}{\mu}\Big)\Big]=b_1(x,\zeta).}
\]
This subtraction needs justification, because $\ell^+_p[k_{1,x}]$ and $k_{1,x}(0,\cdot)$ are not separately integrable; only their difference $e_{1,x}$ is. For $\tau>0$ let $g_\tau(\omega)=\ell^+_p[k_{1,x}(\cdot,\omega)]-k_{1,x}(\tau,\omega)$. Its transform is $\ell^+_p[\hat k_{1,x}]-\hat k_{1,x}(\tau,\zeta)$, because the Fourier transform commutes with the finite Taylor row in the sense of tempered distributions. As $\tau\downarrow0$, $g_\tau\to e_{1,x}$ in $L^1$: near $\omega=0$ the difference $k_{1,x}(\tau,\omega)-k_{1,x}(0,\omega)$ is dominated by $C|\omega|^{2-d}$, and for $|\omega|\ge1$ it is bounded by $C\tau^2|\omega|^{-d}$, both integrable in $m$ tangential variables. Hence $\hat g_\tau\to\hat e_{1,x}$ uniformly, which justifies the subtraction for $\zeta\ne0$.

\begin{figure}[tbp]
\centering
\includegraphics[width=.9\textwidth]{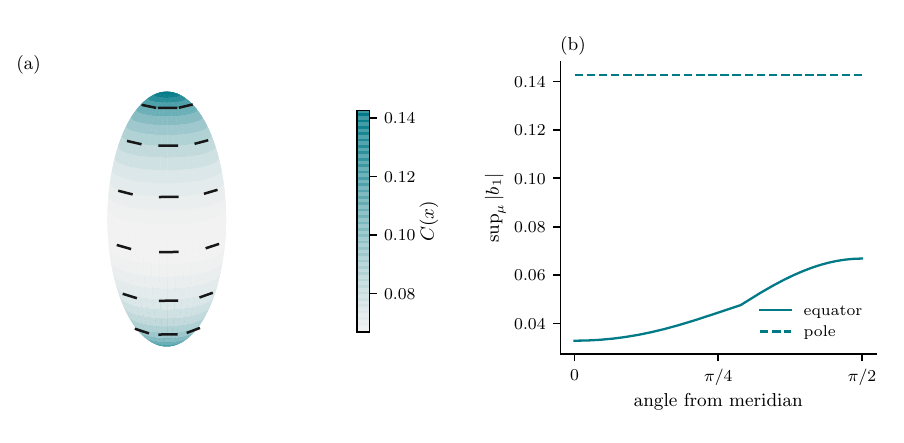}
\caption{Predicted first-order defect on the spheroid $(1,1,2)$, $p=8$. (a) Color shows $C(x)=\sup_{\widehat\xi,\mu}|b_1(x,\widehat\xi,\mu)|$; tangent strokes indicate a maximizing principal direction, nonunique at a pole. (b) The maximum over $\mu$ versus direction at the equator and pole, with angle measured from the meridian. Directional maximization reduces to the principal endpoints because $b_1$ is affine in squared directional cosines. By Theorem~\ref{thm:smooth-boundary-defect}, the maximum of this map, attained at the poles (about $0.14$), is the sharp first-order constant $B$ for this spheroid.}
\label{fig:qbx-spheroid-curvature}
\end{figure}

For planar curves, $\kappa_\perp=0$, recovering the
circle coefficient; for the sphere, both curvatures
equal one, recovering the exact spherical asymptotic.
The kernel calculation therefore identifies the same
first-order defect independently of normal propagation.
We now turn to the uniform kernel estimates that
establish its operator-level consequences. Fig.~\ref{fig:qbx-spheroid-curvature} shows $\sup_\mu|b_1|$ on a prolate spheroid: the defect depends on position and direction, and is largest at the poles, where both principal curvatures are largest.

\section{Operator convergence and stability}
\label{sec:operator-convergence}
Section~\ref{sec:symbol} identifies the first curvature kernel
$e_{1,x}$ and its tangential Fourier transform
$b_1(x,\zeta)$. We now establish the corresponding
operator estimates. Let $\Gamma$ be a compact embedded
$C^4$ hypersurface in $\mathbb R^d$, $d=2,3$, and write
\[
K^Q_r=\frac12(D^{Q,+}_r+D^{Q,-}_r)
\]
for the two-sided Laplace QBX approximation of order $p$,
with exactly integrated expansion coefficients and
centers at $x\pm r n(x)$. We assume $r$ is sufficiently
small that these centers and their normal segments
lie in a uniform tubular neighborhood of $\Gamma$.

The proof has two main ingredients. First, the
cancellation $e_x(\omega;0)=0$, together with uniform
kernel bounds, yields an operator expansion whose
leading term $E_{1,r}$ depends on curvature. Second,
freezing the geometry locally and testing against
oscillatory functions identifies the sharp $L^2$ norm
of that leading operator. We state the theorem first,
then isolate the kernel estimates and localization
argument in numbered lemmas.

\begin{theorem}[Smooth-boundary Laplace QBX defect]
\label{thm:smooth-boundary-defect}
Let $\Gamma\subset\mathbb R^d$, $d=2,3$,
be a compact, closed, embedded $C^4$ hypersurface,
and fix an expansion order $p\ge2$. Assume exact
QBX coefficient integration and sufficiently small,
uniformly admissible center radii $r>0$.
Let $e_{1,x}$ be the curvature kernel identified in
Section~\ref{sec:symbol}, and let $E_{1,r}$ denote its localized
rescaling, defined below. Then
\[
K^Q_r-K=rE_{1,r}+R_r,
\qquad
\|R_r\|_{L^q\to L^q}\le Cr^2,
\quad 1\le q\le\infty.
\]
Moreover, $E_{1,r}$ is uniformly bounded on these
spaces. On $L^2(\Gamma)$, define
\[
B=\max_{\substack{x\in\Gamma\\
\zeta\in T_x^*\Gamma\setminus\{0\}}}
|b_1(x,\zeta)|.
\]
The norm of the leading operator satisfies
\[
\left|
\|E_{1,r}\|_{L^2\to L^2}-B
\right|\le Cr^{2/3},
\]
and consequently
\[
\boxed{
\|K^Q_r-K\|_{L^2\to L^2}
=rB+O(r^{5/3}).
}
\]
All constants are independent of sufficiently small
$r$, with dependence permitted on the fixed boundary,
expansion order, and admissibility parameters.
\end{theorem}

\begin{definition}[Leading curvature operator]\label{def:E1}\normalfont
Choose $\varepsilon>0$ uniformly so that, near every
$x\in\Gamma$, the boundary admits the tangent-plane
parametrization
\[
Y_x(w)=x+w+f_x(w)n(x),\qquad |w|<\varepsilon.
\]
Let $\chi$ be a smooth radial cutoff supported in
$|w|<\varepsilon$, equal to one for $|w|\le\varepsilon/2$.
Writing $m=d-1$ for the tangential dimension, define
\[
(E_{1,r}\sigma)(x)
=\int_{T_x\Gamma}
r^{-m}e_{1,x}(w/r)\chi(|w|)\sigma(Y_x(w))\,dw.
\]
Here $e_{1,x}$ is the curvature kernel derived in
Section~\ref{sec:symbol}, with tangential Fourier transform
$b_1(x,\zeta)$. Its definition already incorporates
the surface Jacobian. The cutoff restricts the
integral to a uniform local graph, while contributions
from the remaining boundary are controlled separately
by the Taylor remainder.
The uniform bounds required for this decomposition
are established in Lemma~\ref{lem:uniform-kernel-bounds}.
\end{definition}

The required estimates follow from the Taylor
reproduction property of the normal rows. For a
smooth function $g$ on either center-to-target segment,
the order-$p$ row satisfies
\[
|\ell_p^\pm[g]-g(0)|
\leq \frac{1}{(p+1)!}
\sup_{|t|\leq1}|g^{(p+1)}(t)|.
\]

\begin{lemma}[Uniform kernel bounds and operator expansion]\label{lem:uniform-kernel-bounds}
Let $\Gamma$ satisfy the hypotheses of Theorem~\ref{thm:smooth-boundary-defect}, let $m=d-1$, and let $e_x(\omega;r)$ be the scaled two-sided defect kernel of Section~\ref{sec:symbol}. Define the radial majorants
\[
\begin{aligned}
M_0(s)&=C\min\{s^{2-d},s^{-m-p}\},\qquad M_2(s)=C\min\{1,s^{1-m-p}\},\\
M_\nabla(s)&=C\min\{s^{1-d},s^{-m-p-1}\}.
\end{aligned}
\]
Uniformly in $x\in\Gamma$, for sufficiently small $r$ and $r|\omega|<\varepsilon$:
\begin{enumerate}[label=(\alph*)]
\item $|\partial_r e_x(\omega;r)|\le M_0(|\omega|)$, if $\Gamma\in C^3$;
\item $|\partial_r^2 e_x(\omega;r)|\le M_2(|\omega|)$, if $\Gamma\in C^4$;
\item the leading kernel $e_{1,x}=\partial_r e_x|_{r=0}$ satisfies $|\nabla_\omega e_{1,x}(\omega)|\le M_\nabla(|\omega|)$, and for even $p$ it decays one power faster: $|e_{1,x}(\omega)|\le C\min\{|\omega|^{2-d},|\omega|^{-m-p-1}\}$;
\item for $p\ge2$, with $E_{1,r}$ as in Definition~\ref{def:E1}, on every $L^q(\Gamma)$ with $1\le q\le\infty$,
\[
\|E_{1,r}\|_{L^q\to L^q}\le C,\qquad \|K^Q_r-K-rE_{1,r}\|_{L^q\to L^q}\le Cr^2.
\]
\end{enumerate}
\end{lemma}
\begin{proof}
The regularity requirements are made explicit by
expressing the scaled graph functions in terms
of the second derivative of $f_x$.
Since $f_x(0)=Df_x(0)=0$, Taylor's integral formula gives
\[
\widetilde f_x(\omega;r)
=\int_0^1(1-s)D^2f_x(sr\omega)[\omega,\omega]\,ds,
\]
\[
a_x(\omega;r)
=\int_0^1sD^2f_x(sr\omega)[\omega,\omega]\,ds.
\]
Consequently, for $k=0,1,2$,
\[
|\partial_r^k\widetilde f_x|+|\partial_r^k a_x|
\le C|\omega|^{2+k}.
\]
These estimates require derivatives of $f_x$ only
through order $2+k$. In particular, no additional
derivative is hidden in the definition of $a_x$.

Now write the exact scaled kernel as
\[
\Phi_x(t,\omega;r)
=(t+ra_x)H_\omega(t-r\widetilde f_x),
\qquad H_\omega(u)=c_d(|\omega|^2+u^2)^{-d/2}.
\]
Scaling gives the derivative bounds
\[
|H_\omega^{(j)}(u)|\le C_j|\omega|^{-d-j}.
\]
For $|\omega|\ge1$, apply the order-$p$ Taylor remainder
in the normal variable $t$ to $\partial_r\Phi_x$ and
$\partial_r^2\Phi_x$. The graph estimates contribute
at most two and three powers of $|\omega|$,
respectively, while the $p+1$ normal derivatives
supply the necessary decay. The resulting bounds
are $C|\omega|^{-m-p}$ and $C|\omega|^{1-m-p}$.

For $|\omega|\le1$, the row evaluations at $t=+1$
and $t=-1$ are uniformly bounded. At the boundary
target $t=0$, the quadratic vanishing of $f_x$ and $a_x$
gives
\[
|\partial_r\Phi_x(0,\omega;r)|\le C|\omega|^{2-d},
\qquad |\partial_r^2\Phi_x(0,\omega;r)|\le C.
\]
Combining the near- and far-field estimates proves
the stated bounds.

\emph{Part (c).} Derivatives in $\omega$ fall either on $H_\omega$ or on $Q_x(\omega)=\mathrm{II}_x(\omega,\omega)$. In both regions each one costs a factor $|\omega|^{-1}$ relative to the bound in (a), which gives $M_\nabla$. For the even-$p$ decay, note that $k_{1,x}$ is even in $t$. When $p$ is even, its Taylor polynomial at $t=0$ of degree $p+1$ is therefore of degree $p$, so the row remainder involves $p+2$ normal derivatives instead of $p+1$, and gains one power of $|\omega|^{-1}$.

\emph{Part (d).} The majorants are integrable over $\mathbb{R}^m$: $M_0$ for every $p\ge1$, and
\[
\int_{|\omega|\le\varepsilon/r}M_2(|\omega|)\,d\omega\le C\Big(1+\int_1^{\varepsilon/r}R^{-p}\,dR\Big)\le C,\qquad p\ge2.
\]
Since $e_x(\omega;0)=0$ (Section~\ref{sec:symbol}), Taylor's theorem in $r$ gives
\[
|e_x(\omega;r)|\le rM_0(|\omega|),\qquad |e_x(\omega;r)-re_{1,x}(\omega)|\le r^2M_2(|\omega|).
\]
The cutoff annulus $\varepsilon/2\le|w|<\varepsilon$ and the part of $\Gamma$ outside the local graph contribute kernels of size $O(r^{p+1})$, by the row remainder applied to a kernel that is smooth there. Each kernel above is bounded by $r^{-m}M(|w_x(y)|/r)$, with $M$ radial, decreasing and integrable, and $|w_x(y)|\ge c|x-y|$. Surface measure is comparable to flat measure in the local charts, so both Schur integrals are bounded by $C\|M\|_{L^1(\mathbb{R}^m)}$. This gives (d) on every $L^q$.
\end{proof}

For later use we record that, when $p\ge2$, the radial majorant of $e_{1,x}$ has a finite second moment,
\[
\int_{\mathbb{R}^m}(1+|\omega|^2)\,M(|\omega|)\,d\omega<\infty .
\]
For odd $p$ this majorant is $M_0$, which needs $p\ge3$; for even $p$ it is the faster bound in (c).

\begin{lemma}[Sharp norm of the leading operator]\label{lem:leading-operator-norm}
Under the hypotheses of Theorem~\ref{thm:smooth-boundary-defect}, with $B$ as defined there, $B>0$ and the maximum is attained. Moreover, uniformly for sufficiently small $r$,
\[
\big|\|E_{1,r}\|_{L^2\to L^2}-B\big|\le Cr^{2/3}.
\]
\end{lemma}

\begin{proof}
\emph{The constant $B$.} The function $b_1$ is continuous on $\{(x,\zeta):\zeta\ne0\}$ and tends to zero uniformly as $\mu\to0$ and as $\mu\to\infty$. Since $\Gamma$ is compact, the maximum is attained. As $\mu\to0$, $\varphi_p'=-e^{-\mu}\mu^p/p!$ and $1-\varphi_p=\mu^{p+1}/(p+1)!+O(\mu^{p+2})$, so
\[
b_1(x,\zeta)=-\frac{p\,\mu^p}{4\,p!}\Big(\kappa_\zeta+\frac{\kappa_\perp}{p+1}\Big)+O(\mu^{p+1}).
\]
A compact closed hypersurface has a point at which $\mathrm{II}_x$ is definite, for example a point farthest from the origin. There $\kappa_\zeta$ and $\kappa_\perp$ have the same sign and do not both vanish, so $b_1(x,\cdot)\not\equiv0$, and $B>0$.

\emph{Sharp norm.} Uniform boundedness of $E_{1,r}$ is Lemma~\ref{lem:uniform-kernel-bounds}(d).
To identify its sharp $L^2$ norm, we first freeze
the geometry at a boundary point $x$. The resulting
tangent-plane convolution operator is
\[
(C_{x,r}f)(v)
=
\int_{\mathbb R^m}
r^{-m}e_{1,x}\left(\frac{v'-v}{r}\right)
f(v')\,dv'.
\]
By Plancherel and the Fourier identity
$\widehat e_{1,x}=b_1(x,\cdot)$,
\[
\|C_{x,r}\|_{L^2\to L^2}
=
\sup_{\zeta\in T_x^*\Gamma\setminus\{0\}}|b_1(x,\zeta)|.
\]
Thus the directional curvature coefficient determines
the exact norm of each frozen operator. The remaining
task is to control the error introduced by allowing
the curvature, tangent spaces, and surface measure
to vary with position.
We accomplish this by localizing the operator to
small boundary patches and comparing each localized
kernel with its frozen counterpart.

Fix boundary patches $U_j$ of diameter $O(\delta)$, centered at $x_j$, with $r\ll\delta\ll1$. Within $U_j$, the second fundamental form differs from its value at $x_j$ by $O(\delta)$, and surface measure differs from flat measure in the tangent-plane coordinates at $x_j$ by $O(\delta^2)$. Since $e_{1,x}$ depends linearly on $\mathrm{II}_x$, these variations are controlled by the kernel bounds of Lemma~\ref{lem:uniform-kernel-bounds}, including the gradient bound (c).
To make the comparison precise, parametrize the patch
by $Y_j(v)$, with $dS=J_j(v)\,dv$. The transformation
\[
f\longmapsto J_j^{1/2}(f\circ Y_j)
\]
is unitary from surface $L^2$ to flat $L^2$, and
\[
J_j^{1/2}=1+O(\delta^2).
\]
For $x=Y_j(v)$, $y=Y_j(v')$, and $u=(v'-v)/r$,
identify $T_x\Gamma$ with $T_{x_j}\Gamma$ by orthogonal
projection and orthonormalization.
The scaled tangent displacement then satisfies
\[
\frac{w_x(y)}r=(I+O(\delta))u+O(r|u|^2).
\]
The variation of $\mathrm{II}$, the change of tangent coordinates, and the surface-measure correction together bound the difference between the transferred local kernel and the frozen convolution kernel by
\[
r^{-m}\big[\delta M_0(|u|)+(\delta|u|+r|u|^2)M_\nabla(|u|)\big],\qquad |u|\le C\delta/r,
\]
with $M_0$ and $M_\nabla$ from Lemma~\ref{lem:uniform-kernel-bounds}. For $p\ge2$ the bracket has $L^1$ norm at most $C(\delta+r)$: the $\delta$-terms are integrable for every $p\ge1$, and the $r$-term contributes $r\int_1^{C\delta/r}R^{-p}\,dR\le Cr$. Schur's test therefore bounds the difference between the localized operator and its frozen counterpart by $C(\delta+r)$, and Plancherel bounds the frozen operator by $B$, giving
\[
\|\mathbf 1_{U_j}E_{1,r}\mathbf 1_{U_j}\|_{L^2\to L^2}\le B+C(\delta+r).
\]
Thus freezing the geometry introduces a controlled
error that vanishes with the patch diameter.
The estimate is uniform over the boundary patches,
allowing the local Plancherel bounds to be assembled
into a global operator estimate.

We now assemble the frozen-operator estimates using
a quadratic partition of unity. Choose smooth
functions $\{\psi_j\}$, supported on boundary
patches of diameter $O(\delta)$, with uniformly
bounded overlap, such that
\[
\sum_j\psi_j^2=1,
\qquad
|\nabla_\Gamma\psi_j|\le C\delta^{-1}.
\]
Define the localized operator
$T_r=\sum_j\psi_jE_{1,r}\psi_j$.
The patchwise estimate from the preceding paragraph,
together with Cauchy--Schwarz and the partition identity,
gives
\[
\|T_r\|_{L^2\to L^2}
\le B+C(\delta+r).
\]
The difference between $T_r$ and $E_{1,r}$ has a useful cancellation. If $\mathcal{K}_r(x,y)$ denotes the kernel of $E_{1,r}$, then, since $\sum_j\psi_j^2=1$, the kernel of their difference is
\[
\tfrac12\sum_j\big(\psi_j(x)-\psi_j(y)\big)^2\mathcal{K}_r(x,y).
\]
Because the partition functions vary on scale $\delta$, the sum of squared differences is at most $C\min\{1,|x-y|^2/\delta^2\}$. The radial majorant of $e_{1,x}$ has a finite second moment (Lemma~\ref{lem:uniform-kernel-bounds}), so the Schur test gives
\[
\|E_{1,r}-T_r\|_{L^2\to L^2}\le C(r/\delta)^2.
\]
Combining the two estimates yields the global
upper bound
\[
\|E_{1,r}\|_{L^2\to L^2}
\le B+C\left(
\delta+r+\frac{r^2}{\delta^2}
\right).
\]
The quadratic partition is essential: it improves
the localization error from first to second order
in $r/\delta$, allowing the sharp constant $B$
to survive passage from frozen operators to the
variable-curvature boundary.

For the lower bound, choose $(x_0,\zeta_0)$ with $\zeta_0\ne0$ at which $|b_1|$ attains its maximum $B>0$; then $\nabla_\zeta b_1(x_0,\zeta_0)=0$. In tangent-plane coordinates $v$ centered at $x_0$, take the wave packet
\[
f_r(v)=\eta(v/\delta)\,e^{i\zeta_0\cdot v/r},
\]
with $\eta$ smooth and supported strictly inside a patch of diameter $O(\delta)$, and measure $E_{1,r}f_r$ on a slightly larger output patch whose complement lies at distance $\gtrsim\delta$ from the support of $f_r$. Outside the output patch, source and target are separated by $|u|\gtrsim\delta/r$, so Chebyshev's inequality with the second moment of the majorant bounds that part of $E_{1,r}f_r$ by $C(r/\delta)^2\|f_r\|_{L^2}$. Within the output patch, the freezing estimate gives
\[
\|(E_{1,r}-C_{x_0,r})f_r\|_{L^2}\le C(\delta+r)\|f_r\|_{L^2},
\]
with the operators compared in local flat $L^2$ coordinates. On the pure oscillation $e^{i\zeta_0\cdot v/r}$ the frozen operator acts by the multiplier $\hat e_{1,x_0}(-\zeta_0)=b_1(x_0,\zeta_0)$, since $b_1$ is even in $\zeta$. Taylor expanding the envelope $\eta((v+ru)/\delta)$ in $u$, the first-order term is
\[
\frac{r}{\delta}\,\nabla\eta(v/\delta)\cdot\int u\,e_{1,x_0}(u)\,e^{i\zeta_0\cdot u}\,du,
\]
a multiple of $\nabla_\zeta b_1(x_0,\zeta_0)=0$, and the second-order remainder is bounded by the second moment:
\[
\|C_{x_0,r}f_r-b_1(x_0,\zeta_0)f_r\|_{L^2}\le C(r/\delta)^2\|f_r\|_{L^2}.
\]
Hence
\[
\|E_{1,r}\|_{L^2\to L^2}\ge B-C\Big(\delta+r+\frac{r^2}{\delta^2}\Big).
\]

Combining the localization upper bound with the
wave-packet lower bound gives, for $p\ge2$,
\[
\left|\|E_{1,r}\|_{L^2\to L^2}-B\right|
\le C\left(\delta+r+\frac{r^2}{\delta^2}\right).
\]
The optimal patch scale balances the geometric
freezing error $\delta$ against the localization
error $(r/\delta)^2$.
Choosing $\delta=r^{2/3}$ therefore yields
\[
\|E_{1,r}\|_{L^2\to L^2}
=B+O(r^{2/3}).
\]
\end{proof}

\begingroup
\begin{proof}[Proof of Theorem~\ref{thm:smooth-boundary-defect}]
By Lemma~\ref{lem:uniform-kernel-bounds}(d), $K^Q_r-K=rE_{1,r}+R_r$, with $\|E_{1,r}\|\le C$ and $\|R_r\|\le Cr^2$ on every $L^q$, $1\le q\le\infty$. By Lemma~\ref{lem:leading-operator-norm} and the reverse triangle inequality,
\[
\begin{aligned}
\big|\|K^Q_r-K\|_{L^2\to L^2}-rB\big|
&\le r\big|\|E_{1,r}\|_{L^2\to L^2}-B\big|+\|R_r\|_{L^2\to L^2}\\
&\le Cr^{5/3}+Cr^2.
\end{aligned}
\]
\end{proof}
\endgroup

\begin{remark}\label{rem:remainders}\normalfont
The two remainders have different origins. The $O(r^2)$ in the operator expansion comes from the kernel. The $O(r^{5/3})$ in the sharp-norm asymptotic comes from the localization in Lemma~\ref{lem:leading-operator-norm}, not from the kernel expansion. Whether the latter can be improved to $O(r^2)$ is discussed in Section~\ref{sec:discussion}.
\end{remark}

\begin{corollary}[One-sided obstruction]\label{cor:onesided}
Under the geometric hypotheses of Theorem~\ref{thm:smooth-boundary-defect}, for every $p\ge1$,
\[
\lim_{r\to0}\|D^{Q,\pm}_r-D^\pm\|_{L^2\to L^2}=\tfrac12 .
\]
\end{corollary}

\begin{proof}
The one-sided defect kernel is $e^\pm_x(\omega;r)=(\ell^\pm_p-\delta_0)[\Phi_x(\cdot,\omega;r)]$. At $r=0$ the flat kernel is odd in $t$ and vanishes at $t=0$ for $\omega\ne0$, so $e^\pm_x(\omega;0)=\pm k_0(\omega)$, where
\[
k_0(\omega)=\ell^+_p\big[c_d\,t\,(|\omega|^2+t^2)^{-d/2}\big]
\]
is the flat one-sided kernel, radial and independent of $x$. The proof of Lemma~\ref{lem:uniform-kernel-bounds}(a) bounds the row and target contributions separately and therefore applies to each side, giving $|e^\pm_x(\omega;r)\mp k_0(\omega)|\le rM_0(|\omega|)$. Since $D^\pm=K\pm\tfrac12I$, the Schur test yields
\[
D^{Q,\pm}_r-D^\pm=\pm\big(C_r-\tfrac12I\big)+O_{L^2\to L^2}(r),
\]
where $C_r$ is defined like $E_{1,r}$ in Definition~\ref{def:E1}, with $e_{1,x}$ replaced by $k_0$.

Because the center lies at $t=1$, $k_0$ is smooth and bounded near $\omega=0$. The row remainder gives $|k_0|\le C\min\{1,|\omega|^{-d-p}\}$ and $|\nabla k_0|\le C\min\{1,|\omega|^{-d-p-1}\}$, so $k_0$ is integrable with a finite first moment for every $p\ge1$. Its transform is $\hat k_0=\tfrac12\varphi_p(\mu)$, since $\mathcal{F}_\omega[c_d\,t\,(|\omega|^2+t^2)^{-d/2}]=\tfrac12\,\mathrm{sgn}(t)\,e^{-|t|\mu}$ and $\ell^+_p[e^{-t\mu}]=\varphi_p(\mu)$.

The localization argument of Lemma~\ref{lem:leading-operator-norm} applies to $C_r-\tfrac12I$ with frozen symbol $\tfrac12(\varphi_p-1)$. It is simpler here, because there is no curvature variation and the identity commutes with the partition of unity. Since $0\le\varphi_p\le1$, every frozen norm is at most $\tfrac12$, so $\|C_r-\tfrac12I\|\le\tfrac12+o(1)$. For the lower bound, wave packets at frequency $\zeta_0$ give $\|C_r-\tfrac12I\|\ge\tfrac12(1-\varphi_p(|\zeta_0|))-o(1)$; let $r\to0$ and then $|\zeta_0|\to\infty$.
\end{proof}

The supremum $\tfrac12$ is approached at high tangential frequency and is not attained. One-sided QBX therefore fails to converge in operator norm, even though it evaluates layer potentials accurately on smooth densities. The obstruction is the filtering of the jump, an identity contribution, and not a failure of polynomial reproduction. The two-sided construction keeps the jump exact and leaves only the $O(r)$ curvature defect of Theorem~\ref{thm:smooth-boundary-defect}.

\begin{corollary}[Compactness]\label{cor:compact}
Under the hypotheses of Theorem~\ref{thm:smooth-boundary-defect}, each $K^Q_r$ is compact on $L^2(\Gamma)$ and on $C(\Gamma)$, and the family $\{K^Q_r:0<r\le r_0\}$ is collectively compact on both spaces. For every $r$, the one-sided reconstructions $K^{Q,\pm}_{\mathrm{one},r}=D^{Q,\pm}_r\mp\tfrac12I$ of the principal-value operator are not compact, so neither one-sided family is collectively compact.
\end{corollary}

\begin{proof}
For fixed $r>0$ the expansion centers lie at distance $r$ from $\Gamma$, so the kernels $\ell^\pm_p[D(x+rt\,n(x),y)]$ of $D^{Q,\pm}_r$ are continuous on $\Gamma\times\Gamma$. Hence $D^{Q,\pm}_r$ and $K^Q_r$ are compact on both spaces. On any interval $[r_1,r_0]$ with $r_1>0$, the kernel of $K^Q_r$ is jointly continuous in $(r,x,y)$, so $r\mapsto K^Q_r$ is norm-continuous there. Theorem~\ref{thm:smooth-boundary-defect} with $q=2$ and $q=\infty$ gives $K^Q_r\to K$ in norm as $r\to0$. The map $r\mapsto K^Q_r$, extended by $K$ at $r=0$, is therefore norm-continuous on $[0,r_0]$, and its image is a norm-compact set of compact operators. Such a set is collectively compact: given $\varepsilon>0$, choose a finite $\varepsilon$-net $K_1,\dots,K_N$ of it; the image of the unit ball under the whole family then lies within $\varepsilon$ of the union of its images under $K_1,\dots,K_N$, which is relatively compact. Finally, $K^{Q,\pm}_{\mathrm{one},r}$ is a compact operator plus $\mp\tfrac12I$, which is not compact on an infinite-dimensional space.
\end{proof}

Since $K^Q_r\to K$ in norm, collective compactness of this continuous family is a consequence of Theorem~\ref{thm:smooth-boundary-defect}, and a weaker statement. In the Nystr\"om theory of Anselone~\citeyearpar{Anselone1971}, collective compactness is needed for discrete approximations. This corollary does not cover families built with coefficient quadrature, where the aliasing of Section~\ref{sec:discrete} enters.

\begin{corollary}[Uniform stability]\label{cor:stability}
Let $\Gamma$ satisfy the hypotheses of Theorem~\ref{thm:smooth-boundary-defect} and be connected, and let $A=-\tfrac12I+K$ be the interior Dirichlet operator. If $Cr\|A^{-1}\|\le\tfrac12$, with $C$ the constant in $\|K^Q_r-K\|\le Cr$, then $A^Q_r=-\tfrac12I+K^Q_r$ is invertible on $L^2(\Gamma)$ and
\[
\|(A^Q_r)^{-1}\|_{L^2\to L^2}\le2\|A^{-1}\|_{L^2\to L^2}.
\]
\end{corollary}

\begin{proof}
Since $K$ is compact, $A$ is Fredholm of index zero, so it suffices that $A$ is injective. Elements of its kernel are continuous: the kernel of $K$ is bounded by $C|x-y|^{2-d}$, so $K$ maps $L^2(\Gamma)$ into $L^q(\Gamma)$ for every $q<\infty$, and $L^q(\Gamma)$ into $C(\Gamma)$ for $q>d-1$. Hence $\varphi=4K^2\varphi$ is continuous. If $A\varphi=0$, the double-layer potential $u$ of $\varphi$ has vanishing interior trace, so $u\equiv0$ in the interior domain. Its normal derivative is continuous across $\Gamma$, so $u$ solves the exterior Neumann problem with zero data and decays at infinity. The exterior is connected because $\Gamma$ is, so $u\equiv0$ there as well, and $\varphi=u_+-u_-=0$; see \citet[Ch.~6]{Kress2014}. The factorization $A^Q_r=A[I+A^{-1}(K^Q_r-K)]$ and a Neumann series then give the bound.
\end{proof}

If $\Gamma$ has several components and one of them encloses another, then $\mathbb{R}^d\setminus\overline{\Omega}$ has bounded components, and $A$ has a nontrivial kernel spanned by densities that are constant on their boundaries. When no component encloses another, $\mathbb{R}^d\setminus\overline{\Omega}$ is connected and the argument above applies unchanged. The standard modification of the formulation restores invertibility, and the same perturbation argument applies provided the added terms are evaluated exactly. All conclusions of this section concern exact coefficient integration; fully discrete schemes are treated in Section~\ref{sec:discrete}.

\begin{remark}[The case $p=1$]\label{rem:p1}\normalfont
For $p=1$, two things change: $\int_{|\omega|\le\varepsilon/r}M_2$ grows like $\log(1/r)$, and the majorant of $e_{1,x}$ has a logarithmically divergent first moment. The proofs of Lemmas~\ref{lem:uniform-kernel-bounds} and~\ref{lem:leading-operator-norm} still go through, with logarithmic losses. The expansion remainder in Lemma~\ref{lem:uniform-kernel-bounds}(d) becomes $Cr^2\log(1/r)$. The commutator and envelope errors in Lemma~\ref{lem:leading-operator-norm} become $C(r/\delta)\log(\delta/r)$, using the first moment truncated at $|u|\le\delta/r$. Choosing $\delta=r^{1/2}$ gives $\|E_{1,r}\|_{L^2\to L^2}=B+O(r^{1/2}\log(1/r))$, and therefore
\[
\|K^Q_r-K\|_{L^2\to L^2}=rB+O(r^{3/2}\log(1/r)).
\]
The bound $\|K^Q_r-K\|\le Cr$ and Corollaries~\ref{cor:onesided}--\ref{cor:stability} hold unchanged.
\end{remark}

Theorem~\ref{thm:smooth-boundary-defect} and its corollaries concern the Laplace double layer with exactly integrated coefficients. Helmholtz QBX and fully discrete schemes need further ingredients, which Sections~\ref{sec:discrete} and~\ref{sec:discussion} discuss.

\section{Discrete consequences}
\label{sec:discrete}
The preceding analysis explains why exact-jump QBX can preserve the stability of a boundary integral operator, but convergence of a discretization requires more than a small operator defect. We must also control how the approximation acts on sufficiently regular densities and how that error interacts with the finite-dimensional approximation space. For analytic planar curves, these ingredients can be established directly. The key is to separate the double-layer potential into a singular part, whose response to the normal row can be described through Fourier symbols, and a smoothing remainder. This decomposition allows us to translate moment reproduction and two-sided cancellation into operator estimates, from which stability and convergence of the Nystr\"om discretization follow.

Let $\Gamma$ be an analytic Jordan curve with a regular $2\pi$-periodic parametrization $x(t)$, extending holomorphically and injectively to a complex strip around the real axis. This extension provides a neighborhood in which the one-sided fields and their Taylor remainders can be controlled. The inverse coordinate $w=x^{-1}$ is understood on the complex neighborhood furnished by the analytic continuation of the parametrization, with injectivity taken modulo the $2\pi$ periodicity. Admissibility requires the normal-row evaluation data to remain within a fixed neighborhood where these analytic continuations and the Taylor remainder estimates are valid. Quantitatively, $rR_*<\rho_0<d_0$ (the row data lie in $|s-1|\le R_*$ in the scaled coordinate, and the analytic neighborhood contains the tube of width $d_0$). We work in the periodic Sobolev spaces $H^q$, with $q>1/2$, and denote by $T_N$ the space of trigonometric polynomials associated with an even $N$-point grid. Let $Q_N$ be the trigonometric interpolation operator at $t_j=2\pi j/N$. Fix the QBX order $p$ and center-to-mesh ratio $\nu>0$, and take
\[
r=\frac{\nu L}{N},
\]
where $L$ is the length of $\Gamma$. The expansion centers are assumed admissible, and the QBX coefficients are, for now, integrated exactly. For the interior Laplace Dirichlet problem, suppose $A=-I/2+K$ is invertible. The exact-jump Nystr\"om scheme then seeks $\sigma_N\in T_N$ satisfying
\[
Q_N A^Q_r\sigma_N=Q_N f,
\]
where $A^Q_r$ is the two-sided operator defined in Section~\ref{sec:rows}.

\begin{theorem}[Exact-coefficient convergence on an analytic curve]
\label{thm:analytic-proposed}
Let $\Gamma$ be an analytic Jordan curve with a regular, counterclockwise,
$2\pi$-periodic parametrization $x$ whose holomorphic extension is injective
modulo periodicity on a strip. Let its inverse coordinate be defined on a
fixed tube of width $d_0>0$. Fix an integer $p\ge1$, $\nu>0$, and $q>1/2$.
For even $N$, set $r=\nu L/N$ and use admissible normal centers, with
$rR_*<\rho_0<d_0$, and exactly integrated QBX coefficients.
Assume $A=-I/2+K:H^q\to H^q$ is invertible. Given
$\sigma\in H^{q+s}$, $s\ge0$, set $f=A\sigma$.
For all sufficiently large $N$, the collocation equation has a unique
solution $\sigma_N\in T_N$, with
\begin{align}
\|\sigma_N\|_{H^q}&\le C\|\sigma\|_{H^q},\\
\|\sigma_N-\sigma\|_{H^q}
 &\le C_{q,s}\bigl(N^{-s}+r^{1+\min(s,p)}\bigr)
       \|\sigma\|_{H^{q+s}}.\label{eq:analytic-proposed}
\end{align}
In particular, $\sigma\in H^{q+p+1}$ gives order $N^{-(p+1)}$.
The constants are independent of $N$ and $\sigma$; they may depend on the
fixed geometry, admissibility neighborhood, $p$, $q$, $s$, $\nu$ and
$\|A^{-1}\|$.
\end{theorem}
The strip and tube hypotheses specify the complex neighborhood used by
this proof; they do not require an analytic density. Here
$\|f\|_{H^q}^2=\sum_m\langle m\rangle^{2q}|\widehat f(m)|^2$,
$\langle m\rangle=\max(1,|m|)$, and we use the representative space
$T_N=\operatorname{span}\{e^{imt}:-N/2\le m<N/2\}$.
The ensuing argument gives the theorem with this convention.

\paragraph{Idea of the proof}
On an analytic curve, the response of each one-sided QBX operator to a Fourier mode has an exact expansion in the conformal coordinate $w=x^{-1}$. Along the normal, write the normalized phase of the one-sided field as $\exp(\mu u)\exp(q(u))$, with $u=s-1$ and $q(u)=\sum_{k\ge2}\beta_ku^k$. The row then acts as
\[
F=\sum_{j\ge0}a_j\,\varphi_p^{(j)}(\mu),\qquad a_j=[u^j]\exp(q(u)),
\]
so the geometry enters only through the coefficients $a_j$, and the evaluation rule only through derivatives of the flat symbol. Here $a_0=1$ and $a_1=0$. The first curvature-dependent coefficients have opposite signs on the two sides, and in the two-sided difference $G_m(t)=\overline{F^+_p(-m;t)}-F^-_p(m;t)$ both the flat terms and the parametrization-speed terms cancel. This leaves
\[
G_m(t)=r\kappa(t)\mu\varphi''_p(\mu)+O(r^2),\qquad |\partial_t^jG_m(t)|\le Cr\min\{1,\mu^p\},
\]
uniformly in $m$, with $\mu=mr/|x'(t)|$. The derivative bounds come from Cauchy estimates for the $\beta_k$ on a fixed complex strip. Splitting the double layer into its periodic Cauchy part and an analytic remainder gives
\[
K^Q_r-K=\tfrac12\,\mathrm{Re}\,\mathrm{Op}(G_m\mathbf 1_{m>0})+E_r,\qquad \|E_r\|_{H^q\to H^q}\le Cr^{p+1}.
\]
The real part and the average together contribute a factor $\tfrac14$, so the leading symbol is $\tfrac14r\kappa\mu\varphi''_p$: the planar case of the coefficient $b_1$ of Section~\ref{sec:symbol}. These bounds give
\[
\|K^Q_r-K\|_{H^{q+s}\to H^q}\le Cr^{1+\min(s,p)},\qquad s\ge0.
\]
With $s=0$ this is the $O(r)$ stability bound. With $s=p$ it is the $O(r^{p+1})$ consistency bound. Theorem~\ref{thm:analytic-proposed} then follows by a standard perturbation argument for trigonometric collocation~\citep{dominguez2024}. Appendix~\ref{app:analytic} gives the complete proof.

\paragraph{Relation to Theorem~\ref{thm:smooth-boundary-defect}}
Theorems~\ref{thm:smooth-boundary-defect} and~\ref{thm:analytic-proposed} answer different questions under different hypotheses, and neither implies the other. Theorem~\ref{thm:smooth-boundary-defect} holds on $C^4$ curves and surfaces. It controls the $L^2$ operator norm of the continuous exact-coefficient approximation, with a sharp constant. Theorem~\ref{thm:analytic-proposed} is restricted to analytic curves. It works in $H^q$ with $q>\tfrac12$, where trigonometric collocation is defined, and it supplies the higher-order consistency bound $r^{1+\min(s,p)}$ on smoother densities. Neither ingredient follows from Theorem~\ref{thm:smooth-boundary-defect}. In the planar case both theorems identify the same first-order symbol, $\tfrac14\kappa\mu\varphi''_p$. The natural bridge between them is an $H^q$ version of the kernel estimates of Section~\ref{sec:operator-convergence}, together with a consistency bound on $C^k$ curves. We expect the kernel route to supply both, which would give Nystr\"om convergence on smooth curves without analyticity. We have not proved this.

The preceding convergence result assumes exact integration of the QBX expansion coefficients. In practice, these coefficients are commonly evaluated by applying a trapezoidal rule to an oversampled representation of the density. This introduces an error distinct from truncating the local expansion. To describe it, let $M=o_s N$, where $o_s$ is an integer oversampling factor, and let $D^{Q,\pm,M}_r$ denote the one-sided QBX operator with coefficients computed using the $M$-point trapezoidal rule. For a trigonometric density $\sigma_N\in T_N$, define the shifted Fourier representation
\[
(S_{jM}\sigma_N)(t)=\sum_n\widehat{\sigma}_N(n)e^{i(n-jM)t}.
\]
The coefficient quadrature then satisfies the exact identity
\[
D^{Q,\pm,M}_r\sigma_N=\sum_{j\in\mathbb Z}D^{Q,\pm}_rS_{jM}\sigma_N,
\]
where $D^{Q,\pm}_r$ uses exact coefficients and the operators are understood through their complex-linear extensions. The identity follows from the Fourier aliasing formula for the periodic trapezoidal rule: a mode $n$ contributes not only through its true frequency, but also through the shifted frequencies $n-jM$. Thus, coefficient quadrature applies the exact QBX operator to additional, aliased density modes. The resulting error is governed by the response of the normal row to these frequencies, rather than by its polynomial reproduction order alone.

The aliasing identity explains why increasing $N$ alone need not eliminate coefficient-quadrature error. Since the density contains only frequencies $|n|\le N/2$, every nontrivial shifted mode satisfies $|n-jM|\ge(o_s-\tfrac12)N$. Its scaled frequency is therefore bounded below by
\[
\mu_*=\frac{r(o_s-\tfrac12)N}{\max_t|x'(t)|}
=\frac{\nu L(o_s-\tfrac12)}{\max_t|x'(t)|}.
\]
At fixed $p$, $\nu$, and $o_s$, this quantity is independent of $N$. Refinement consequently does not move the aliased modes farther into the exponentially decaying tail of the QBX filter. More precisely, the analytic-curve symbol estimates give a coefficient-quadrature perturbation bound of the form below. For $q>1/2$, sufficiently small $r$, and any fixed $0<\varepsilon<1$, the estimate on $T_N$ is
\[
\left\|Q_N(D^{Q,\pm,M}_r-D^{Q,\pm}_r)\right\|_{T_N\subset H^q\to H^q}
\le C_\varepsilon(1+\mu_*)^{p+1}e^{-(1-\varepsilon)\mu_*}+O(e^{-cN}),
\]
in the corresponding periodic Sobolev operator norm.
Here the small-radius threshold and the constant may depend on
$\varepsilon$, $q$, $p$, $\nu$ and the fixed analytic neighborhood.
The summation uses the integer oversampling convention in an essential
way: at the target nodes $e^{-ijMt}=1$, and hence
$Q_N[b(t)e^{i(n-jM)t}]=Q_N[b(t)e^{int}]$.
The resulting symbol on $T_N$ is the sum of the one-sided responses at
$n-jM$, $j\ne0$. In estimating its tangential derivatives one first
uses an exponential bound with a smaller loss than $\varepsilon$,
then spends the remaining loss on Cauchy estimates in a narrowed strip.
The Fourier-symbol bound used above therefore applies with
$C_\varepsilon(1+\mu)^{p+1}e^{-(1-\varepsilon)\mu}$.
Since $Nr=\nu L$ is fixed and positive, the sum over the shifted
frequencies is geometrically convergent, with constants allowed to
depend on $\nu$; the analytic-kernel Fourier coefficients contribute
the exponentially small term in $N$.

On the circle, the exact aliasing formula shows that the perturbation at the Nyquist frequency approaches a nonzero limit when $o_s$ is fixed. This establishes a genuine worst-mode error floor, although the error for a particular smooth density may be considerably smaller. To keep the quadrature contribution below the $N^{-(p+1)}$ truncation scale, it is sufficient to increase $\mu_*$ proportionally to $\log N$, with appropriate lower-order corrections. At fixed $p$ and $\nu$, this leads to the practical scaling $o_s\sim\log N$.

The convergence estimate is asymptotic, and its order need not be visible at practical resolutions. On an analytic curve, continuing the Cauchy representation across the boundary involves the inverse parametrization $w=x^{-1}$. Complex critical points of the parametrization produce branch points of $w$. These limit the analytic continuation of the layer potential, and hence the radius of convergence of its local expansions. Let $\delta_*$ be the distance from the boundary to the nearest such singularity on the side opposite the expansion centers. A Taylor-tail model, in which the error behaves like $r^{p+1}/(\delta_*(r+\delta_*)^p)$, predicts that the order observed between resolutions $N/2$ and $N$ is
\[
\alpha_{\rm eff}=(p+1)-p\log_2\Big(\frac{1+r/\delta_*}{1+r/(2\delta_*)}\Big),
\]
where $r=\nu L/(N/2)$ is the center distance at the coarser resolution. This approaches $p+1$ only once $r\ll\delta_*$. For the Kress kite~\citep{ColtonKress2019} ($\delta_*=0.0419$), the prediction has no fitted parameter, and it matches the observed orders to within $0.08$ over the tested resolutions. The model is a prediction, not a proved estimate. It assumes that the nearest geometric singularity dominates, and that the density, the coefficient quadrature and roundoff contribute nothing comparable. Its message is that the onset of the asymptotic rate is governed by the complex geometry of the boundary, not by its local curvature.

\begingroup
\renewcommand{\topfraction}{.9}
\renewcommand{\bottomfraction}{.9}
\renewcommand{\textfraction}{.08}
\renewcommand{\floatpagefraction}{.95}
\section{Numerical verification}\label{sec:numerics}
We now examine how the symbol calculus manifests in numerical discretizations. The experiments address three questions: whether the exact symbols predict the behavior of assembled operators, whether restoring the jump prevents the spectral deterioration associated with one-sided QBX, and whether the curvature coefficient $b_1$ captures the leading defect on surfaces. We distinguish calculations based on exact harmonic fields from matrices assembled using numerical coefficient quadrature. The circle and sphere provide exact modal references, while planar kite geometries and prolate spheroids test the predictions beyond these symmetric cases. In three dimensions, the discretizations use quadrature-built modal spaces rather than unrestricted Nystr\"om grids. The operator estimates themselves are proved in Section~\ref{sec:operator-convergence}. The experiments test the predicted constants and show how the mechanism appears in assembled finite-dimensional systems.

\begin{figure}[tbp]
\centering
\includegraphics[width=.9\textwidth]{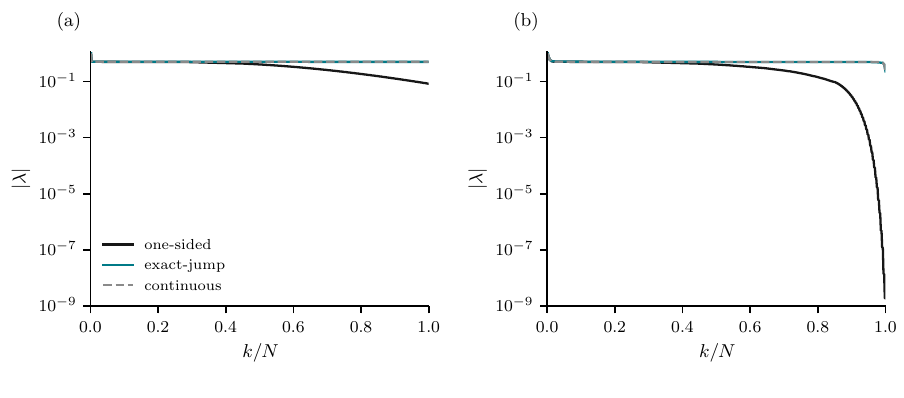}
\caption{Spectra of the interior Dirichlet operators, $N=512$, $p=6$, $\nu=3$, sorted by magnitude. (a) Unit circle, from the exact multipliers of Section~\ref{sec:exact}, $r=2\pi\nu/N$. (b) Kress kite, assembled with trigonometric density interpolation and coefficient oversampling 8, $r=\nu L/N$. Black: one-sided $D^{Q,-}_r$. Teal: two-sided $A^Q_r$. Gray: the continuous operator. The one-sided spectrum decays toward zero at high frequency, while the two-sided spectrum stays near $-\tfrac12$. Imaginary parts are below $1.2\times10^{-5}$ throughout.}
\label{fig:qbx-circle-kite-spectra}
\end{figure}
\begin{figure}[tbp]
\centering
\includegraphics[width=.9\textwidth]{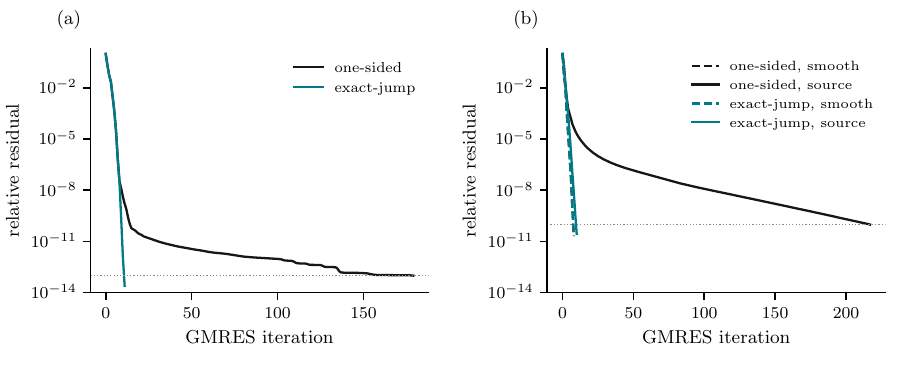}
\caption{Unpreconditioned GMRES. (a) Kress kite, $N=512$, $p=6$, $\nu=3$, coefficient oversampling 8, datum $\log|z-1.08|$. (b) Spheroid $(1,1,2)$, $n=64$, $p=4$, $\nu=3$. Dashed: smooth datum $e^{0.3z+0.2x}$. Solid: Newton potential of a source at $(1.25,0,0.2)$. Black: one-sided. Teal: two-sided. Dotted: the tolerance ($10^{-13}$ in (a), $10^{-10}$ in (b)).}
\label{fig:qbx-gmres}
\end{figure}

We begin with the interior Laplace Dirichlet problem on the unit circle and the Kress kite. Fig.~\ref{fig:qbx-circle-kite-spectra} compares the spectra of the one-sided and exact-jump QBX operators at $N=512$, expansion order $p=6$, and center ratio $\nu=3$. On the circle, the eigenvalues follow the exact Fourier multipliers of Section~\ref{sec:exact}; on the kite, the operators are assembled using trigonometric density interpolation and coefficient quadrature with oversampling factor eight. In both geometries, one-sided QBX strongly attenuates the high-frequency part of the spectrum, driving eigenvalues toward zero, whereas the exact-jump construction keeps them away from the origin. The distinction also appears in iterative solution (Fig.~\ref{fig:qbx-gmres}(a)). For the kite with boundary data generated by $\log|z-1.08|$, unrestarted GMRES with the exact-jump operator reaches a relative residual of $10^{-13}$ in 11 iterations. With the one-sided operator the residual falls at a similar rate to about $10^{-10}$, then stalls, and it takes 179 iterations to reach $10^{-13}$. The stall comes from the eigenvalues that one-sided QBX pushes toward zero. They belong to high tangential frequencies, which this datum excites only weakly, so the penalty appears only at tight tolerances. The spheroid experiment below uses a nearby exterior source, which excites these modes strongly, and the gap then appears at every practical tolerance. The circle calculation establishes the underlying spectral mechanism exactly; the kite results demonstrate its consequences in an assembled, nonsymmetric discretization.

To isolate the curvature mechanism from coefficient-quadrature error, we first test the predictions on exact separable harmonic fields on prolate spheroids with semi-axes $(1,1,c)$, $c=2$ and $1.25$. Unlike the sphere, these surfaces have distinct principal curvatures, so oscillations in the azimuthal, meridional and mixed directions see different values of $\kappa_\xi$ and $\kappa_\perp$. Fig.~\ref{fig:qbx-spheroid-curvature} maps the predicted coefficient.

At the level of the row symbol, take $p=4,8$, $r=0.02,0.05$, and sampled frequencies $0<\mu\le3p$. The measured directional maxima of the first-order defect agree with $b_1$ to within about $1.5\%$, and the remainders scale like $r^2$ (Fig.~\ref{fig:qbx-spheroid-defect-test}(b)). This confirms both curvature terms of $b_1$, including the transverse term that is absent in two dimensions.

At the level of the operator, Fig.~\ref{fig:qbx-spheroid-defect-test}(a) shows norms of $K^Q_r-K$ over finitely many spherical-harmonic blocks, normalized by $rB$. Block norms are lower bounds for the full norm. At $r=0.04$ and $0.08$ the ratios lie between $0.945$ and $0.990$, and their affine extrapolations to $r=0$ lie between $0.994$ and $0.999$. Two radii cannot establish a rate, but the data are consistent with ratios approaching $1$ linearly in $r$. That is what an $O(r^2)$ remainder in Theorem~\ref{thm:smooth-boundary-defect} would produce; the proved remainder is $O(r^{5/3})$ (Remark~\ref{rem:remainders}).

\begin{figure}[tbp]
\centering
\includegraphics[width=.9\textwidth]{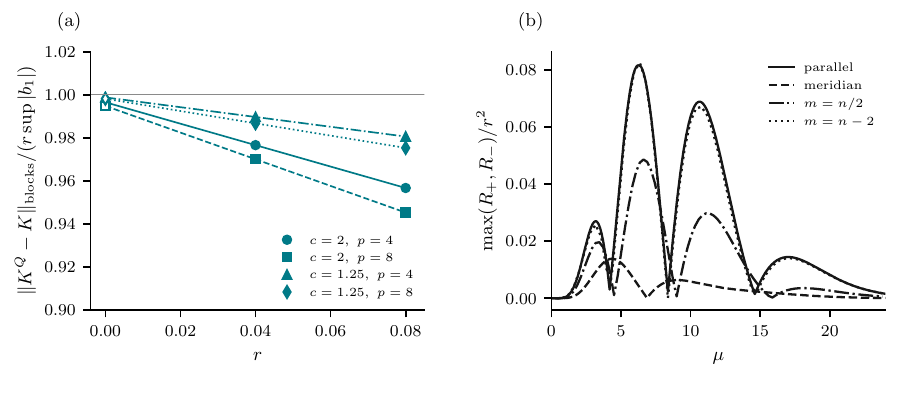}
\caption{(a) Norms of $K^Q_r-K$ over finitely many blocks, normalized by $rB$, on spheroids $(1,1,c)$, $c=2,1.25$, $p=4,8$. Markers: $r=0.04,0.08$. Lines: affine extrapolation to $r=0$. (b) Largest one-sided row remainder divided by $r^2$, for $c=2$, $p=8$, $r=0.02$, over $0<\mu\le3p$, for parallel, meridional and mixed oscillations. The remainders stay bounded, consistent with $O(r^2)$.}
\label{fig:qbx-spheroid-defect-test}
\end{figure}

We next examine whether the spectral repair persists when the QBX operators are assembled numerically. On the unit sphere and prolate spheroid $(1,1,2)$, azimuthal Fourier decomposition reduces the surface discretization to modal blocks, with densities represented using associated-Legendre interpolation and QBX coefficients computed by surface quadrature. These are quadrature-built modal spectral/Galerkin discretizations, rather than unrestricted tensor-product Nystr\"om schemes. At $n=64$ generating-curve nodes, all azimuthal modes through degree 63 are retained, and the coefficient quadrature is independently refined. On the spheroid, with $p=4$ and $\nu=3$, the one-sided operator has smallest singular value $2.435\times10^{-4}$ and condition number approximately 4118, compared with $0.4831$ and $2.08$, respectively, for the exact-jump operator. The computed spectra show the same distinction (Fig.~\ref{fig:qbx-discrete3d-spectra}): high-degree one-sided singular values extend toward zero, while the exact-jump singular values remain near the retained continuous spectrum. On the sphere, the assembled modal symbols agree with their exact formulas to within $1.32\times10^{-11}$. These results demonstrate that the mechanism survives coefficient quadrature in the tested finite-dimensional spaces, without establishing a general three-dimensional discrete convergence theorem.

\begin{figure}[tbp]
\centering
\includegraphics[width=.9\textwidth]{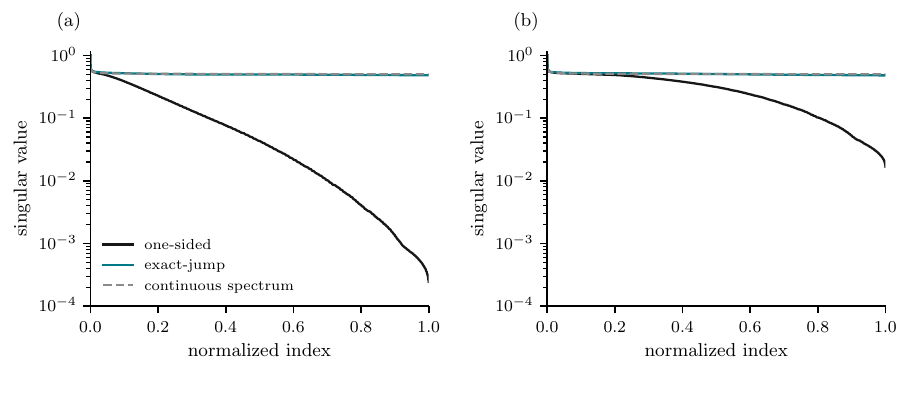}
\caption{Singular values of the quadrature-built interior Dirichlet operators on the spheroid $(1,1,2)$, with $n=64$ generating-curve nodes, $|m|\le\ell<64$ and $r=3\Delta$: (a) $p=4$, (b) $p=8$. Black: one-sided $D^{Q,-}_r$. Teal: two-sided $A^Q_r$. Gray: the retained continuous spectrum. The smallest one-sided singular value is $2.4\times10^{-4}$ for $p=4$ and $1.7\times10^{-2}$ for $p=8$; for the two-sided operator it is $0.48$ in both cases.}
\label{fig:qbx-discrete3d-spectra}
\end{figure}

The effect of spectral filtering on iterative solution also depends strongly on the right-hand side. To demonstrate this, we solve the spheroid system with two different data: the smooth function $e^{0.3z+0.2x}$ and the Newton potential generated by a nearby exterior source at $(1.25,0,0.2)$. At $n=64$, $p=4$, and $\nu=3$, unpreconditioned GMRES reaches a relative residual of $10^{-10}$ in eight iterations for either method with the smooth datum. For the nearby-source datum, however, the one-sided operator requires 217 iterations, compared with only 10 for exact-jump QBX (Fig.~\ref{fig:qbx-gmres}(b)). The difference reflects how strongly the right-hand side excites components affected by high-frequency filtering; the severe conditioning penalty of the one-sided operator may be nearly invisible for very smooth data. Thus, successful solves with smooth manufactured solutions do not necessarily indicate a stable discretization. Together with the spectral and curvature measurements, these results illustrate why the operator-level perspective is important: pointwise accuracy, conditioning, and iterative convergence are related, but distinct properties of a numerical method.

\FloatBarrier
\endgroup

\section{Discussion and open problems}
\label{sec:discussion}
The central distinction in this paper is between evaluating a layer potential accurately and preserving the properties of the operator that must then be inverted. The normal-row formulation turns the first into a question of moment reproduction and the second into a question of frequency response. For the double layer, keeping the jump exact removes the flat filtering error and leaves a curvature-dependent defect. On the circle and sphere this defect is given by exact symbols. On general $C^4$ curves and surfaces, Theorem~\ref{thm:smooth-boundary-defect} shows that it determines the operator norm, with the sharp constant $B$. On analytic curves, Theorem~\ref{thm:analytic-proposed} turns the same cancellation into high-order Nystr\"om convergence.

The proof of Theorem~\ref{thm:smooth-boundary-defect} uses only the scaled layer kernel, Taylor remainders along the normal, the Schur test, and Plancherel's theorem for frozen convolution operators. It needs no pseudodifferential calculus, and its regularity requirement is modest. The normal-propagation derivation of Section~\ref{sec:symbol} is not used in the proof, but it explains each term of $b_1$: the $\kappa_\xi$ term comes from the change of tangential frequency along the normal, and the $\kappa_\perp$ terms from the curvature correction to the normal decay rate.

Several questions remain open. The first is the sharp-norm remainder. Theorem~\ref{thm:smooth-boundary-defect} gives $O(r^{5/3})$, while the spheroid data of Section~\ref{sec:numerics} are consistent with $O(r^2)$, the order of the operator expansion itself (Remark~\ref{rem:remainders}). The second is the bridge between the two main theorems: an $H^q$ version of the kernel estimates, together with a consistency bound on $C^k$ curves, would give Nystr\"om convergence on smooth curves without analyticity. The third is Helmholtz QBX. The leading coefficient of the double layer should be unchanged at fixed wavenumber, but the comparison between Fourier--Bessel truncation and the normal Taylor row must be made uniform at the level of the kernel. The fourth is fully discrete schemes in three dimensions, which require the stability of the chosen approximation space and a three-dimensional analogue of the aliasing analysis of Section~\ref{sec:discrete}. Finally, collective compactness of families built with coefficient quadrature remains open; this is the form of Wala's question that matters for Nystr\"om theory.

These results suggest a general principle for boundary integral discretizations: operator structure that is known analytically should be kept exact rather than entrusted to an approximate evaluation rule. For the double layer, this means treating the jump exactly and approximating only the principal-value part, from the average of the two one-sided evaluations. More broadly, the normal-row viewpoint applies to any target-side scheme defined by moment conditions, such as the equispaced hedgehog of Section~\ref{sec:rows}, although the conclusions proved here do not transfer automatically. The question is not only how accurately a discretization evaluates an operator, but which of the operator's properties survive the approximation.

\backmatter

\section*{Declarations}
\bmhead{Conflict of Interest} The author declares that there is no conflict of interest.
\bmhead{Funding} No funding was received for conducting this study.
\bmhead{Author Contributions} Not applicable.
\bmhead{Acknowledgements} Not applicable.
\bmhead{Code availability} Code reproducing all numerical results is available at \url{https://github.com/circlespie/qbx-symbol-calculus}.
\bmhead{Use of AI tools} Large language model tools were used to assist with derivations, drafting and code. The author directed the work and takes full responsibility for its content. All numerical results are verified by the computational checks in the accompanying repository, which reproduce every value and figure in the paper.

\begin{appendices}
\section{Proof of Theorem~\ref{thm:analytic-proposed}}\label{app:analytic}
This appendix proves Theorem~\ref{thm:analytic-proposed}; the notation is that of Section~\ref{sec:discrete}.
\subsection{Phase-moment expansion and the curvature cancellation}
The required estimates follow from separating the geometry of the curve from the action of the normal row. In the analytic coordinate $w=x^{-1}$, the response to a Fourier mode admits an exact phase-moment expansion: its coefficients depend on the geometry, while the evaluation rule enters through derivatives of $\varphi_p$. The flat contributions to the interior and exterior symbols are identical and cancel in their difference
\[
G_m(t)=\overline{F_p^+(-m;t)}-F_p^-(m;t),\qquad m\ge1.
\]
To see the cancellation, put $u=s-1$ and expand the normalized phase of either one-sided conformal mode as
\[
\exp(\mu u)\exp(q(u)),\qquad q(u)=\sum_{k\ge2}\beta_k u^k.
\]
Writing
\[
a_j=[u^j]\exp(q(u)),
\]
the exact action of the normal row becomes
\[
F=\sum_{j\ge0}a_j\varphi_p^{(j)}(\mu).
\]
This separates geometry, contained in the coefficients $a_j$, from the evaluation rule, contained in derivatives of the flat symbol. In particular,
\[
a_0=1,\qquad a_1=0.
\]
For the interior and exterior modes, respectively, the first nontrivial coefficients are
\[
a_{2,\mathrm{int}}=\mu r\epsilon,\qquad a_{2,\mathrm{ext}}=-\mu r\epsilon,
\]
where
\[
\epsilon=-\frac{\kappa}{2}+\frac{ia}{2|x'(t)|},\qquad a=\frac{d}{dt}\log|x'(t)|.
\]
After conjugating the exterior contribution as prescribed in the definition of $G_m$, their difference is
\[
\overline{a_{2,\mathrm{ext}}}-a_{2,\mathrm{int}}
=-\mu r(\epsilon+\overline\epsilon)=\kappa\mu r.
\]
The parametrization-speed contribution therefore cancels, leaving the curvature term. The analytic continuation and Cauchy estimates control the higher phase coefficients and their tangential derivatives, yielding the uniform symbol bounds stated below.
The normalized fields used here are
$e^{im(w(x(t)+uv)-t)}$ for the interior, with $v=rn(t)$,
and $e^{-im(w(x(t)+uv)-t)}$ for the exterior, with $v=-rn(t)$.
Since $n=-ix'/|x'|$, their linear phase coefficient is $\mu$ on both
sides. The inverse-function identity $w''=-x''/(x')^3$ and
$x''/x'=a+i\kappa|x'|$ give exactly the two quadratic coefficients above.
The phase series converges on a disk containing the row data, so the
finite Taylor functional can be interchanged with that series.

\subsection{Cauchy estimates for the phase coefficients}
For completeness, the estimates controlling this interchange also give
uniformity in frequency. Choose a fixed $\rho_0<d_0$, put
$\rho=r/\rho_0$, and set
\[
W=\sup_t\sup_{|z-x(t)|\le\rho_0}|w(z)-t|,
\qquad \Lambda=\frac{W\max|x'|}{\rho_0}.
\]
Local branches of $w$ are chosen near $t$ in this expression.
Cauchy's estimate gives $|\beta_k|\le\mu \Lambda\rho^{k-1}$. On
$|u|=U\le(2\rho)^{-1}$ it follows that
\begin{align*}
|q(u)|&\le2\mu \Lambda\rho U^2,&
|q(u)-\beta_2u^2|&\le2\mu \Lambda\rho^2U^3,\\
|a_j|&\le2\mu \Lambda\rho U^{2-j}e^{2\mu \Lambda\rho U^2},&
|a_j-\beta_j|&\le2(\mu \Lambda\rho)^2U^{4-j}e^{2\mu \Lambda\rho U^2}.
\end{align*}
The last two bounds hold for $j\ge2$, by applying Cauchy's estimate to
$e^q-1$ and $e^q-1-q$, respectively.
For the QBX filter, differentiation of the finite Poisson sum gives
\[
|\varphi_p^{(j)}(\mu)|\le C_p2^j(1+\mu)^p e^{-\mu},
\qquad
|\varphi_p^{(j)}(\mu)|\le C_p2^j\mu^{p+1-j}
\quad(0<\mu\le1,\ j\le p+1).
\]

\subsection{Uniform symbol bounds at low and high frequency}
For transition and high frequencies, take $U=4$. The geometric sum in
$j$ is then convergent, and $r$ can be chosen small enough that
$e^{2\mu \Lambda\rho U^2}$ consumes only a fixed fraction of the exponential
decay of the filter. Thus $F-\varphi_p=O(r)$ uniformly, including the
unbounded frequency range. Removing the quadratic term leaves
$\beta_j$, $j\ge3$, and $a_j-\beta_j$. Their sums are bounded by
$C(\rho^2\mu+\rho^2\mu^2)(1+\mu)^p e^{-c\mu}$, hence by
$C\rho^2$ uniformly.

At low frequencies, $m\ge1$ implies
$\rho\le C_1\mu$, where $C_1=\max|x'|/\rho_0$.
Taking $U=(2C_1\mu)^{-1}$ instead gives
$|a_j|\le C\rho(2C_1\mu)^{j-1}$.
For $j\le p+1$ each product $a_j\varphi_p^{(j)}$ is
$O(\rho\mu^p)$; for $j>p+1$ the tail is geometric when
$2C_1(2)\mu\le1/2$. The intervening compact interval is covered by
the preceding fixed-$U$ bound. This proves
$|F-\varphi_p|\le Cr\min(1,\mu^p)$ on both sides.

\subsection{Tangential derivatives}
Tangential derivatives require more than this amplitude bound.
Continue the speed as
$v(t)=(x'(t)\overline{x'(\bar t)})^{1/2}$ in a narrower strip,
choosing the positive branch on the real axis. There $\mu=mr/v(t)$
lies in a fixed sector $\operatorname{Re}\mu\ge|\mu|/2$.
The same estimates hold with $|\mu|$ and
$e^{-c\operatorname{Re}\mu}$, after shrinking $r$ and the strip.
The continuation of the conjugated difference is
\[
G_m(t)=\overline{F_p^+(-m;\bar t)}-F_p^-(m;t),
\]
not pointwise conjugation at complex $t$. Since
$\overline{\mu(\bar t)}=\mu(t)$, the flat terms cancel there as well.
Cauchy's estimates on a fixed smaller strip now bound every fixed
number of $t$-derivatives with constants independent of $m$ and $r$.
The speed is bounded above and below, so $|\mu|$ in these estimates
is uniformly comparable to $mr$.

Writing $\mu=mr/|x'(t)|$, the resulting bounds are
\begin{align*}
G_m(t)&=r\kappa(t)\mu\varphi_p''(\mu)+O(r^2),\\
|\partial_t^j G_m(t)|&\le Cr\min\{1,\mu^p\},
\end{align*}
where the constant in the second estimate may depend on $j$, but not on $m$ or $r$. The distinction is important: the defect is $O(r)$ on frequencies of order $r^{-1}$, but decreases like $r^{p+1}m^p$ at fixed frequency. The remaining analytic part of the layer operator contributes an $O(r^{p+1})$ Taylor remainder.

\subsection{Splitting the periodic Cauchy kernel and the smoothing remainder}
The operator estimate follows from an explicit decomposition. Splitting the Cauchy integral into its periodic singular part and an analytic-kernel remainder gives, on real densities,
\begin{align*}
K^Q_r-K&=\tfrac12\operatorname{Re}\operatorname{Op}(G_m(t)\mathbf 1_{m>0})+E_r,\\*
\|E_r\|_{H^q\to H^q}&\le C_q r^{p+1}.
\end{align*}
Here $\operatorname{Op}$ denotes the periodic Fourier-symbol operator,
\[
\operatorname{Op}(b)f(t)=\sum_{m\in\mathbb Z}b(t,m)\widehat f(m)e^{imt},
\]
and $E_r$ collects the Taylor remainder of the analytic-kernel part. For complex Sobolev spaces, $\operatorname{Re}\operatorname{Op}(b)$ is replaced by its complex-linear extension $\tfrac12(\operatorname{Op}(b)+\operatorname{Op}(\widetilde b))$, where $\widetilde b(t,m)=\overline{b(t,-m)}$; this agrees with the real-linear expression on real densities. The derivative bounds on $G_m$ control the first term between periodic Sobolev spaces, while the second is already of order $r^{p+1}$. Together they yield the estimate below.
\[
\|K^Q_r-K\|_{H^{q+s}\to H^q}
\le C_{q,s}r^{1+\min(s,p)},\qquad s\ge0.
\]
Thus, the same cancellation yields both the $O(r)$ operator control needed for stability and the $O(r^{p+1})$ consistency estimate on sufficiently regular densities.

To justify the decomposition and its norm, subtract the periodic Cauchy
kernel before applying the row:
\[
\frac{x'(\tau)}{x(\tau)-x(w)}-\frac12\cot\frac{\tau-w}{2}.
\]
The residues at $\tau=w$ cancel, and injectivity modulo periodicity
excludes other singularities in a smaller tube. The difference has an
analytic kernel. The singular part of the interior Cauchy field retains
positive Fourier modes and half the constant mode; the exterior part
retains minus the negative modes and minus half the constant mode.
For a real density, $\widehat f(-m)=\overline{\widehat f(m)}$.
Combining these two parts with $D=-\operatorname{Re}C$ therefore gives
$\tfrac12\operatorname{Re}\operatorname{Op}(G_m\mathbf1_{m>0})$
for the averaged defect. The constant part is reproduced by the row.
On complex densities the displayed symmetrization includes the reflected
negative-frequency symbol; in particular its total prefactor is
$1/4$ in front of each of the two Fourier-symbol operators.

For the analytic-kernel part, pairing its kernel with $f\in H^q$
gives a holomorphic field $g$ bounded on a fixed smaller tube by
$C_q\|f\|_{H^q}$. At center $c(t)$ its Taylor remainder is
\[
\frac{1}{2\pi i}\oint_{|z-c(t)|=\rho_0/2}
\frac{g(z)}{z-x(t)}
\left(\frac{x(t)-c(t)}{z-c(t)}\right)^{p+1}\,dz.
\]
For sufficiently small $r$, the contour stays inside that tube.
Differentiating after parametrizing the contour gives
$\|E_rf\|_{C^k}\le C_{q,k}r^{p+1}\|f\|_{H^q}$ for each fixed $k$;
choosing $k$ large enough yields the required $H^q$ bound.

\subsection{Sobolev estimates for the symbol operator}
For the symbol part, write $b(t,m)=\sum_k\widehat b_k(m)e^{ikt}$ and
choose $J=\lceil|q|\rceil+2$. Integration by parts bounds
$|\widehat b_k(m)|$ by
$\langle k\rangle^{-J}\max_{j\in\{0,J\}}\|\partial_t^jb(\cdot,m)\|_\infty$.
Multiplication by $e^{ikt}$ costs at most
$2^{|q|}\langle k\rangle^{|q|}$ in $H^q$. Summing the resulting
operator norms gives
\[
\|\operatorname{Op}(b)\|_{H^{q+s}\to H^q}
\le5\,2^{|q|}\sup_m\langle m\rangle^{-s}
 \max_{j\in\{0,J\}}\|\partial_t^jb(\cdot,m)\|_\infty,
\]
since $\sum_k\langle k\rangle^{|q|-J}<5$.
Apply this to the positive-frequency symbol and its reflected conjugate.
Splitting the supremum at $|m|=r^{-1}$ gives
\[
\sup_{m\ge1}\langle m\rangle^{-s}r\min(1,(mr)^p)
\le C_s r^{1+\min(s,p)}.
\]
This establishes the Sobolev estimate from tangential derivative bounds,
not just from the pointwise amplitude of the symbol.

\subsection{Interpolation and the Nystr\"om perturbation argument}
The interpolation step uses, for $q>1/2$ and $s\ge0$,
\[
\|Q_N\|_{H^q\to H^q}\le C_q,\qquad
\|(I-Q_N)f\|_{H^q}\le C_{q,s}N^{-s}\|f\|_{H^{q+s}}.
\]
The periodic formulation follows the Nystr\"om framework
of~\citet{dominguez2024}; the sharp interpolation estimate used here
can be checked directly from its Fourier alias representation.
For $-N/2\le n<N/2$,
\[
\widehat{Q_Nf}(n)=\sum_{j\in\mathbb Z}\widehat f(n+jN),\qquad
\sum_{j\ne0}\langle n+jN\rangle^{-2(q+s)}
\le C_{q,s}N^{-2(q+s)}.
\]
Weighted Cauchy--Schwarz bounds the squared $H^q$ norm of the aliased
part by $C_{q,s}N^{-2s}\|f\|_{H^{q+s}}^2$. The omitted
Fourier tail satisfies the same bound. At $s=0$ this also gives
uniform boundedness of $Q_N$.
The condition $q>1/2$ both makes nodal evaluation continuous and ensures
summability of the Fourier alias weights
$\sum_{j\ne0}|j|^{-2q}$; thus interpolation is bounded on the same
space in which invertibility is assumed.
In the perturbation argument below, $M_N$ acts on all of $H^q$,
whereas its restriction to $T_N$ is $Q_NA^Q_r$.
Because $K:H^q\to H^{q+1}$ is bounded, the interpolation estimate
makes $\|(Q_N-I)K\|_{H^q\to H^q}=O(N^{-1})$.
For sufficiently large $N$, the perturbation is less than
$(2\|A^{-1}\|)^{-1}$, giving
$\|M_N^{-1}\|\le2\|A^{-1}\|$.
If $M_Nu\in T_N$, applying $I-Q_N$ gives
$-(I-Q_N)u/2=0$, so $u\in T_N$.
This also proves that the inverse produces a collocation solution.

These estimates yield the convergence result for the exact-jump Nystr\"om method. Under the assumptions above, for sufficiently large $N$, the discrete equation has a unique solution $\sigma_N\in T_N$, and
\[
\|\sigma_N-\sigma\|_{H^q}
\le C\left(N^{-s}+r^{1+\min(s,p)}\right)
\|\sigma\|_{H^{q+s}},\qquad s\ge0.
\]
In particular, taking $s=p+1$ and $r=\nu L/N$ gives convergence of order $N^{-(p+1)}$. The proof is a direct perturbation argument. Define
\[
M_N=-I/2+Q_NK^Q_r,
\]
which agrees with the collocation operator on $T_N$. Then
\[
M_N-A=(Q_N-I)K+Q_N(K^Q_r-K).
\]
The first term tends to zero in operator norm because $K$ is smoothing and trigonometric interpolation converges on smooth functions; the second is $O(r)$ by the preceding estimates. Since $A$ is invertible, $M_N$ consequently has a uniformly bounded inverse for sufficiently large $N$. Finally,
\[
M_N(\sigma_N-\sigma)=\frac12(I-Q_N)\sigma+Q_N(K-K^Q_r)\sigma.
\]
The interpolation estimate controls the first term, while the consistency estimate controls the second, giving the stated error bound. Thus, stability follows from uniform operator control, and high-order convergence follows from moment reproduction on regular densities.
\end{appendices}

\bibliography{refs}


\begin{thebibliography}{17}
\ifx \bisbn   \undefined \def \bisbn  #1{ISBN #1}\fi
\ifx \binits  \undefined \def \binits#1{#1}\fi
\ifx \bauthor  \undefined \def \bauthor#1{#1}\fi
\ifx \batitle  \undefined \def \batitle#1{#1}\fi
\ifx \bjtitle  \undefined \def \bjtitle#1{#1}\fi
\ifx \bvolume  \undefined \def \bvolume#1{\textbf{#1}}\fi
\ifx \byear  \undefined \def \byear#1{#1}\fi
\ifx \bissue  \undefined \def \bissue#1{#1}\fi
\ifx \bfpage  \undefined \def \bfpage#1{#1}\fi
\ifx \blpage  \undefined \def \blpage #1{#1}\fi
\ifx \burl  \undefined \def \burl#1{\textsf{#1}}\fi
\ifx \doiurl  \undefined \def \doiurl#1{\url{https://doi.org/#1}}\fi
\ifx \betal  \undefined \def \betal{\textit{et al.}}\fi
\ifx \binstitute  \undefined \def \binstitute#1{#1}\fi
\ifx \binstitutionaled  \undefined \def \binstitutionaled#1{#1}\fi
\ifx \bctitle  \undefined \def \bctitle#1{#1}\fi
\ifx \beditor  \undefined \def \beditor#1{#1}\fi
\ifx \bpublisher  \undefined \def \bpublisher#1{#1}\fi
\ifx \bbtitle  \undefined \def \bbtitle#1{#1}\fi
\ifx \bedition  \undefined \def \bedition#1{#1}\fi
\ifx \bseriesno  \undefined \def \bseriesno#1{#1}\fi
\ifx \blocation  \undefined \def \blocation#1{#1}\fi
\ifx \bsertitle  \undefined \def \bsertitle#1{#1}\fi
\ifx \bsnm \undefined \def \bsnm#1{#1}\fi
\ifx \bsuffix \undefined \def \bsuffix#1{#1}\fi
\ifx \bparticle \undefined \def \bparticle#1{#1}\fi
\ifx \barticle \undefined \def \barticle#1{#1}\fi
\bibcommenthead
\ifx \bconfdate \undefined \def \bconfdate #1{#1}\fi
\ifx \botherref \undefined \def \botherref #1{#1}\fi
\ifx \url \undefined \def \url#1{\textsf{#1}}\fi
\ifx \bchapter \undefined \def \bchapter#1{#1}\fi
\ifx \bbook \undefined \def \bbook#1{#1}\fi
\ifx \bcomment \undefined \def \bcomment#1{#1}\fi
\ifx \oauthor \undefined \def \oauthor#1{#1}\fi
\ifx \citeauthoryear \undefined \def \citeauthoryear#1{#1}\fi
\ifx \endbibitem  \undefined \def \endbibitem {}\fi
\ifx \bconflocation  \undefined \def \bconflocation#1{#1}\fi
\ifx \arxivurl  \undefined \def \arxivurl#1{\textsf{#1}}\fi
\csname PreBibitemsHook\endcsname

\bibitem[\protect\citeauthoryear{Anselone}{1971}]{Anselone1971}
\begin{bbook}
\bauthor{\bsnm{Anselone}, \binits{P.M.}}:
\bbtitle{Collectively Compact Operator Approximation Theory and Applications to
  Integral Equations}.
\bpublisher{Prentice-Hall},
\blocation{Englewood Cliffs, NJ}
(\byear{1971})
\end{bbook}
\endbibitem

\bibitem[\protect\citeauthoryear{{af Klinteberg} and
  Tornberg}{2017}]{afklinteberg2017}
\begin{barticle}
\bauthor{\bsnm{{af Klinteberg}}, \binits{L.}},
\bauthor{\bsnm{Tornberg}, \binits{A.-K.}}:
\batitle{{Error estimation for quadrature by expansion in layer potential
  evaluation}}.
\bjtitle{Advances in Computational Mathematics}
\bvolume{43}(\bissue{1}),
\bfpage{195}--\blpage{234}
(\byear{2017})
\doiurl{10.1007/s10444-016-9484-x}
\end{barticle}
\endbibitem

\bibitem[\protect\citeauthoryear{Barnett}{2014}]{Barnett2014}
\begin{barticle}
\bauthor{\bsnm{Barnett}, \binits{A.H.}}:
\batitle{Evaluation of layer potentials close to the boundary for {Laplace} and
  {Helmholtz} problems on analytic planar domains}.
\bjtitle{SIAM Journal on Scientific Computing}
\bvolume{36}(\bissue{2}),
\bfpage{A427}--\blpage{A451}
(\byear{2014})
\doiurl{10.1137/120900253}
\end{barticle}
\endbibitem

\bibitem[\protect\citeauthoryear{Colton and Kress}{2019}]{ColtonKress2019}
\begin{bbook}
\bauthor{\bsnm{Colton}, \binits{D.}},
\bauthor{\bsnm{Kress}, \binits{R.}}:
\bbtitle{Inverse Acoustic and Electromagnetic Scattering Theory},
\bedition{4}th edn.
\bsertitle{Applied Mathematical Sciences},
vol. \bseriesno{93}.
\bpublisher{Springer},
\blocation{Cham}
(\byear{2019}).
\doiurl{10.1007/978-3-030-30351-8}
\end{bbook}
\endbibitem

\bibitem[\protect\citeauthoryear{Dominguez and Turc}{2024}]{dominguez_elastic}
\begin{barticle}
\bauthor{\bsnm{Dominguez}, \binits{V.}},
\bauthor{\bsnm{Turc}, \binits{C.}}:
\batitle{{Nystr{\"o}m discretizations of boundary integral equations for the
  solution of 2D elastic scattering problems}}.
\bjtitle{Journal of Computational and Applied Mathematics}
\bvolume{440},
\bfpage{115622}
(\byear{2024})
\doiurl{10.1016/j.cam.2023.115622}
\end{barticle}
\endbibitem

\bibitem[\protect\citeauthoryear{Dominguez and Turc}{2025}]{dominguez2024}
\begin{barticle}
\bauthor{\bsnm{Dominguez}, \binits{V.}},
\bauthor{\bsnm{Turc}, \binits{C.}}:
\batitle{{Stability estimates of Nystr{\"o}m discretizations of Helmholtz
  decomposition boundary integral equation formulations for the solution of
  Navier scattering problems in two dimensions with Dirichlet boundary
  conditions}}.
\bjtitle{IMA Journal of Numerical Analysis}
\bvolume{45}(\bissue{5}),
\bfpage{2880}--\blpage{2920}
(\byear{2025})
\doiurl{10.1093/imanum/drae078}
\end{barticle}
\endbibitem

\bibitem[\protect\citeauthoryear{Epstein et~al.}{2013}]{epstein2013}
\begin{barticle}
\bauthor{\bsnm{Epstein}, \binits{C.L.}},
\bauthor{\bsnm{Greengard}, \binits{L.}},
\bauthor{\bsnm{Kl{\"o}ckner}, \binits{A.}}:
\batitle{On the convergence of local expansions of layer potentials}.
\bjtitle{SIAM Journal on Numerical Analysis}
\bvolume{51}(\bissue{5}),
\bfpage{2660}--\blpage{2679}
(\byear{2013})
\doiurl{10.1137/120902859}
\end{barticle}
\endbibitem

\bibitem[\protect\citeauthoryear{Girouard et~al.}{2022}]{gklp2022}
\begin{barticle}
\bauthor{\bsnm{Girouard}, \binits{A.}},
\bauthor{\bsnm{Karpukhin}, \binits{M.}},
\bauthor{\bsnm{Levitin}, \binits{M.}},
\bauthor{\bsnm{Polterovich}, \binits{I.}}:
\batitle{The {Dirichlet-to-Neumann} map, the boundary {Laplacian}, and
  {H{\"o}rmander}'s rediscovered manuscript}.
\bjtitle{Journal of Spectral Theory}
\bvolume{12}(\bissue{1}),
\bfpage{195}--\blpage{225}
(\byear{2022})
\doiurl{10.4171/JST/399}
\end{barticle}
\endbibitem

\bibitem[\protect\citeauthoryear{Kl{\"o}ckner et~al.}{2013}]{klockner2013}
\begin{barticle}
\bauthor{\bsnm{Kl{\"o}ckner}, \binits{A.}},
\bauthor{\bsnm{Barnett}, \binits{A.}},
\bauthor{\bsnm{Greengard}, \binits{L.}},
\bauthor{\bsnm{O'Neil}, \binits{M.}}:
\batitle{{Quadrature by expansion: A new method for the evaluation of layer
  potentials}}.
\bjtitle{Journal of Computational Physics}
\bvolume{252},
\bfpage{332}--\blpage{349}
(\byear{2013})
\doiurl{10.1016/j.jcp.2013.06.027}
\end{barticle}
\endbibitem

\bibitem[\protect\citeauthoryear{Kress}{2014}]{Kress2014}
\begin{bbook}
\bauthor{\bsnm{Kress}, \binits{R.}}:
\bbtitle{Linear Integral Equations},
\bedition{3}rd edn.
\bsertitle{Applied Mathematical Sciences},
vol. \bseriesno{82}.
\bpublisher{Springer},
\blocation{New York}
(\byear{2014})
\end{bbook}
\endbibitem

\bibitem[\protect\citeauthoryear{Lin et~al.}{2026}]{qbmax2026}
\begin{botherref}
\oauthor{\bsnm{Lin}, \binits{C.}},
\oauthor{\bsnm{Wei}, \binits{X.}},
\oauthor{\bsnm{Kl{\"o}ckner}, \binits{A.}}:
Quadrature by Matched Asymptotic Expansion ({QBMAX}): Accelerating Evaluation
  of Layer Potentials with Boundary Layers.
arXiv:2609.10857
(2026).
\url{https://arxiv.org/abs/2609.10857}
\end{botherref}
\endbibitem

\bibitem[\protect\citeauthoryear{Morse et~al.}{2021}]{MorseRahimianZorin2021}
\begin{barticle}
\bauthor{\bsnm{Morse}, \binits{M.J.}},
\bauthor{\bsnm{Rahimian}, \binits{A.}},
\bauthor{\bsnm{Zorin}, \binits{D.}}:
\batitle{A robust solver for elliptic {PDEs} in {3D} complex geometries}.
\bjtitle{Journal of Computational Physics}
\bvolume{442},
\bfpage{110511}
(\byear{2021})
\doiurl{10.1016/j.jcp.2021.110511}
\end{barticle}
\endbibitem

\bibitem[\protect\citeauthoryear{Rachh et~al.}{2017}]{RachhKlocknerONeil2017}
\begin{barticle}
\bauthor{\bsnm{Rachh}, \binits{M.}},
\bauthor{\bsnm{Kl{\"o}ckner}, \binits{A.}},
\bauthor{\bsnm{O'Neil}, \binits{M.}}:
\batitle{Fast algorithms for {Quadrature by Expansion I}: Globally valid
  expansions}.
\bjtitle{Journal of Computational Physics}
\bvolume{345},
\bfpage{706}--\blpage{731}
(\byear{2017})
\doiurl{10.1016/j.jcp.2017.04.062}
\end{barticle}
\endbibitem

\bibitem[\protect\citeauthoryear{Taylor}{2011}]{taylor2011}
\begin{bbook}
\bauthor{\bsnm{Taylor}, \binits{M.E.}}:
\bbtitle{Partial Differential Equations {II}: Qualitative Studies of Linear
  Equations},
\bedition{2}nd edn.
\bsertitle{Applied Mathematical Sciences},
vol. \bseriesno{116}.
\bpublisher{Springer},
\blocation{New York}
(\byear{2011}).
\doiurl{10.1007/978-1-4419-7052-7}
\end{bbook}
\endbibitem

\bibitem[\protect\citeauthoryear{Wala}{2019}]{wala2019}
\begin{botherref}
\oauthor{\bsnm{Wala}, \binits{M.M.}}:
High-order numerical methods for layer potential evaluation.
PhD thesis,
University of Illinois at Urbana-Champaign
(2019).
\url{https://www.ideals.illinois.edu/items/113771}
\end{botherref}
\endbibitem

\bibitem[\protect\citeauthoryear{Wala and Kl{\"o}ckner}{2018}]{wala2018}
\begin{barticle}
\bauthor{\bsnm{Wala}, \binits{M.}},
\bauthor{\bsnm{Kl{\"o}ckner}, \binits{A.}}:
\batitle{{A fast algorithm with error bounds for Quadrature by Expansion}}.
\bjtitle{Journal of Computational Physics}
\bvolume{374},
\bfpage{135}--\blpage{162}
(\byear{2018})
\doiurl{10.1016/j.jcp.2018.05.006}
\end{barticle}
\endbibitem

\bibitem[\protect\citeauthoryear{Wala and
  Kl{\"o}ckner}{2019}]{WalaKlockner2019}
\begin{barticle}
\bauthor{\bsnm{Wala}, \binits{M.}},
\bauthor{\bsnm{Kl{\"o}ckner}, \binits{A.}}:
\batitle{A fast algorithm for {Quadrature by Expansion} in three dimensions}.
\bjtitle{Journal of Computational Physics}
\bvolume{388},
\bfpage{655}--\blpage{689}
(\byear{2019})
\doiurl{10.1016/j.jcp.2019.03.024}
\end{barticle}
\endbibitem

\end{thebibliography}

\end{document}